\RequirePackage{fix-cm}
\documentclass{iopjournal}

\usepackage{amsmath, amssymb, amsthm}
\usepackage{mathtools}
\usepackage{tikz}
\usepackage[capitalise,noabbrev]{cleveref}

\renewcommand{\articletype}[1]{{\vspace*{-8mm}\noindent \Large \sf \phantom{Journal Name}}\par
  \vspace*{8mm}\noindent{\scriptsize \sf \bfseries \phantom{\MakeUppercase{#1}}}}

\newtheorem{thm}{Theorem}[section]
\newtheorem{lem}[thm]{Lemma}
\newtheorem{prop}[thm]{Proposition}

\theoremstyle{definition}
\newtheorem{defn}[thm]{Definition}
\theoremstyle{remark}
\newtheorem{rem}[thm]{Remark}

\crefname{thm}{Theorem}{Theorems}
\crefname{lem}{Lemma}{Lemmas}
\crefname{prop}{Proposition}{Propositions}
\crefname{cor}{Corollary}{Corollaries}
\crefname{defn}{Definition}{Definitions}
\crefname{rem}{Remark}{Remarks}
\AddToHook{env/lem/begin}{\crefalias{thm}{lem}}
\AddToHook{env/prop/begin}{\crefalias{thm}{prop}}
\AddToHook{env/cor/begin}{\crefalias{thm}{cor}}
\AddToHook{env/defn/begin}{\crefalias{thm}{defn}}
\AddToHook{env/rem/begin}{\crefalias{thm}{rem}}

\newcommand{\tile}[1]{\ensuremath{\mathsf{#1}}}

\begin{document}

\articletype{Paper}

\title{Mansfield's Backbiting Method is Ergodic on Lattice Boxes}

\author{Jason Cantarella$^1$\orcid{0000-0002-0613-6131} and Seth Nelson$^1$\orcid{0009-0008-7550-0719}}

\affil{$^1$Department of Mathematics, University of Georgia, Athens, GA 30602, USA}

\email{Jason.Cantarella@uga.edu, Seth.Nelson@uga.edu}


\begin{abstract}
Hamiltonian paths and cycles on lattice regions are a classical model for dense polymer melts. In this paper, we provide a theoretical underpinning for algorithms which sample these configurations by proving that Mansfield's backbiting moves are ergodic on Hamiltonian paths in $a \times b \times c$ boxes in the cubic lattice as long as two of the dimensions are at least six and the third is even. This answers an old mathematical question and provides a new ergodicity proof for a physically relevant model. The proof combines a surprisingly easy inductive step requiring only a few pages of mathematics with a surprisingly hard base case requiring a lengthy computer-assisted proof. Our result justifies the use of backbiting samplers for confined self-avoiding chains and rings. 
\end{abstract}

\section{Introduction}\label{sec:intro}

In this paper, we consider a simple model for a compact linear polymer: a Hamiltonian path on a rectangular box in the cubic lattice. This model goes back to Flory~\cite{floryStatisticalThermodynamicsSemiflexible1956,gujratiValidityFloryHuggins1981}. A Hamiltonian path in a box is also the usual lattice picture of a globular protein in its native
state~\cite{chanCompactPolymers1989,kondevConformationalEntropyCompact1998}. For instance, Shakhnovich and
Gutin~\cite{shakhnovichEnumerationAllCompact1990} enumerated the $103\,346$ Hamiltonian paths on the
$3\times3\times3$ cube, counted up to symmetry, as the conformations of a heteropolymer of
$27$ monomers. A Hamiltonian cycle in a cube is the simplest model of a collapsed ring
polymer whose knot type has come to equilibrium. Such a ring is expected to be heavily
knotted~\cite{mansfieldKnotsHamiltonCycles1994,luaFractalStatisticalProperties2004,luaUnderknottedOverknottedPolymers2005},
and the statistics of its knots are still under investigation~\cite{jansevanrensburgRelativeKnotProbabilities2025}. It is the opposite of the
unknotted crumpled globule that has been proposed for the folding of
chromatin~\cite{grosbergRoleTopologicalConstraints1988,lieberman-aidenComprehensiveMappingLongRange2009,halversonMeltRingsChromosome2014}.

Sampling Hamiltonian paths is quite difficult because every site in the box is occupied; the usual pivot algorithm never accepts a move and there is no room for local moves.  
In 1982, Marc Mansfield~\cite{mansfieldMonteCarloStudies1982} introduced an elegant Markov chain method based on the~\emph{backbite} move: an
end of the chain bonds to a neighboring site of the same chain, and that site gives up one
of its earlier bonds, chosen so that the chain stays in one piece (\cref{fig:backbite})\footnote{Olaj and
Lantschbauer~\cite{olajSimulationChainArrangement1982} published chain-breaking moves for
dense melts in the same year, and date their method to 1978.}. Precisely, let $G$ be a graph and $H$ a Hamiltonian path on $G$. For $H = v_0, \ldots, v_n$, a backbite selects an endpoint $x$ of $H$ and a vertex $y$ adjacent to $x$ in $G$, but not adjacent in $H$. Along the subpath of $H$ from $y$ to $x$, it chooses the next vertex $z$ after $y$, and performs the addition and deletion $+xy - yz$. The resulting graph $H'=H +xy-yz$ is another Hamiltonian path on $G$. The vertex $y$ may be the other endpoint of $H$. We refer to the vertex $y$ as the \textit{pivot}, and we often say that $x$ bites onto $y$. We note that backbites are reversible: $H'+zy-yx=H$.

Moves of this kind are now standard in atomistic simulations of
melts~\cite{mavrantzasUsingMonteCarlo2021} and appear in a wide variety of physical and biophysical simulations~\cite{deutschLongRangeMoves1997,oberdorfSecondaryStructuresLong2006,jacobsenUnbiasedSamplingGlobular2008,bohnConformationalPropertiesCompact2009,jacobsenDemixingCompactPolymers2010,kinneyCrossingComplexitySpacefilling2020}. Mansfield used his method to sample cycles as well, finding experimentally that the two endpoints of the path are expected to be adjacent every $O(n)$ steps and recording these configurations as sampled cycles~\cite{mansfieldUnbiasedSamplingLattice2006}. The Self-Assembly
Monte Carlo method of Fornasa, Slongo and Micheletti~\cite{fornasaSelfassemblyMonteCarlo2026}
is another variant, which allows rings to form during backbites. Its states consist of
chains and rings, and it has been run on systems of about $10^9$
bonds\footnote{We proved elsewhere that it is ergodic, under conditions that cover those
runs~\cite{cantarellaErgodicitySAMCSampler2026}. That proof passes through states that
contain rings, and it says nothing about backbites alone.}.

The move is actually much older. Knuth~\cite{knuthHamiltonianPathsCycles2025Web} traces it to Euler's memoir of 1759 on the
knight's tour~\cite{eulerSolutionQuestionCurieuse1766}, which finds tours by reversing a
stretch at the end of a path. In graph theory it is called a rotation. It has been a
standard tool for proving that random graphs have Hamiltonian paths and cycles, and for
finding them, since P\'osa~\cite{posaHamiltonianCircuitsRandom1976} used it in 1976 to show
that random graphs with enough edges are
Hamiltonian~(see also~\cite{angluinFastProbabilisticAlgorithms1979,komlosLimitDistributionExistence1983}).

\definecolor{bbIndigo}{HTML}{1B1F8A}
\definecolor{bbLavender}{HTML}{D1D3F2}
\definecolor{bbRed}{HTML}{FF0000}
\begin{figure}[tb]
\centering
\begin{tikzpicture}[
    lat/.style={gray!35, line width=0.4pt},
    conf/.style={line width=1.4pt, line cap=round, line join=round},
    added/.style={conf, bbIndigo},
    toadd/.style={line width=1.4pt, line cap=round, bbIndigo, dash pattern=on 2.5pt off 2pt},
    gone/.style={line width=1pt, bbRed, dash pattern=on 2.5pt off 2pt},
    dot/.style={circle, fill=black, inner sep=0pt, minimum size=2.6pt},
    endpt/.style={circle, fill=black, inner sep=0pt, minimum size=5.5pt},
    lbl/.style={font=\small},
    captext/.style={font=\small, align=center},
  ]
  \newcommand{\lattice}{%
    \draw[lat] (0,0) grid (3,3);
    \foreach \x in {0,...,3} \foreach \y in {0,...,3} \node[dot] at (\x,\y) {};}
  \newcommand{\fixedpart}{(0,0) -- (3,0) -- (3,3) -- (1,3)}
  \newcommand{\movedpart}{(0,3) -- (0,1) -- (2,1) -- (2,2) -- (1,2)}

  \begin{scope}[scale=0.8]
    \lattice
    \draw[conf] \fixedpart -- \movedpart;
    \draw[toadd] (1,2) -- (1,3);
    \node[endpt] at (1,2) {};
    \node[endpt] at (0,0) {};
    \node[lbl] at (1.28,1.72) {$x$};
    \node[lbl, above=2pt] at (1,3) {$y$};
    \node[lbl, above=2pt] at (0,3) {$z$};
    \node[captext] at (1.5,-0.9) {(a)};
  \end{scope}

  \draw[-stealth, thick] (3.0,1.2) -- (3.8,1.2);

  \begin{scope}[xshift=4.4cm, scale=0.8]
    \fill[bbLavender] (1,3) -- (0,3) -- (0,1) -- (2,1) -- (2,2) -- (1,2) -- cycle;
    \lattice
    \draw[conf] \fixedpart;
    \draw[conf] \movedpart;
    \draw[added] (1,2) -- (1,3);
    \draw[gone] (1,3) -- (0,3);
    \node[endpt] at (0,0) {};
    \node[lbl] at (1.28,1.72) {$x$};
    \node[lbl, above=2pt] at (1,3) {$y$};
    \node[lbl, above=2pt] at (0,3) {$z$};
    \node[captext] at (1.5,-0.9) {(b)};
  \end{scope}

  \draw[-stealth, thick] (7.4,1.2) -- (8.2,1.2);

  \begin{scope}[xshift=8.8cm, scale=0.8]
    \lattice
    \draw[conf] \fixedpart;
    \draw[conf] \movedpart;
    \draw[added] (1,2) -- (1,3);
    \node[endpt] at (0,3) {};
    \node[endpt] at (0,0) {};
    \node[lbl] at (1.28,1.72) {$x$};
    \node[lbl, above=2pt] at (1,3) {$y$};
    \node[lbl, above=2pt] at (0,3) {$z$};
    \node[captext] at (1.5,-0.9) {(c)};
  \end{scope}
\end{tikzpicture}
\caption{A backbite, drawn on the $4\times 4$ grid. Large dots are the ends of the path.
(a)~A Hamiltonian path with an end $x$, and a neighbor $y$ of $x$ in the grid that is not
its neighbor on the path. (b)~Adding the edge $xy$ closes a cycle. Of the two path edges
at $y$, exactly one lies on this cycle, the edge $yz$. (c)~Deleting $yz$ leaves a new
Hamiltonian path. The two paths share all but one of their edges, but the end has moved
from $x$ to $z$, and the stretch between them is now traversed in the opposite direction.}
\label{fig:backbite}
\end{figure}
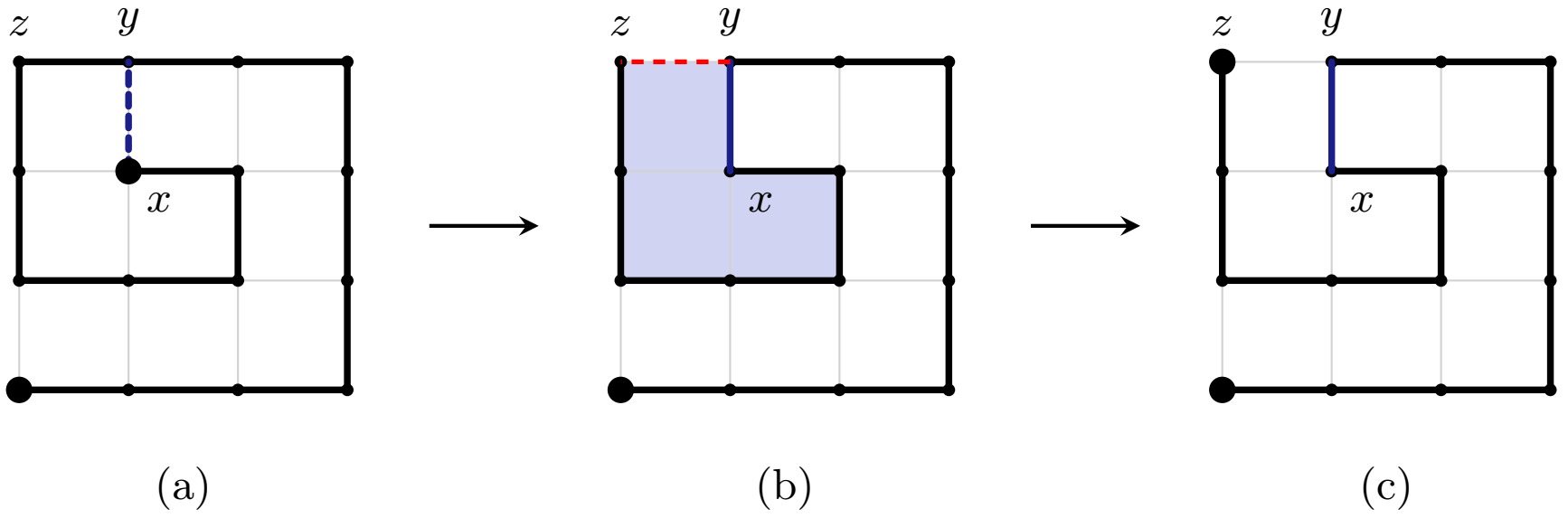

All of this work rests on an assumption. It is easy to see that transition probabilities may be chosen to make the stationary distribution of the Markov chain uniform on its support\footnote{This passes almost without comment in Mansfield's original paper, but is noted in~\cite{mansfieldUnbiasedSamplingLattice2006}.}, but it has proven to be very hard to show that this support is the entire sample space of Hamiltonian paths---to establish ergodicity, backbites must be able to carry any Hamiltonian path to any other. Mansfield wrote in 1982 that his
arguments were not a mathematical demonstration of
ergodicity~\cite{mansfieldMonteCarloStudies1982}. For lattice boxes
ergodicity has been checked in small cases and otherwise assumed.
Mansfield~\cite{mansfieldUnbiasedSamplingLattice2006} verified it for $28$ boxes of at most
$32$ sites, six of them three-dimensional: for $27$ by exhaustive enumeration, and for the
$3\times3\times3$ cube by a sampling run that found every conformation. He supported it by
a statistical test for about $110$ boxes of at most $300$ sites, and noted that what was
missing was ``a rigorous proof of ergodicity for lattices of arbitrary size''. Oberdorf \emph{et
al.}~\cite{oberdorfSecondaryStructuresLong2006} checked the squares of side $3$ to $6$ and
report that they could not find a proof.
Jacobsen~\cite{jacobsenUnbiasedSamplingGlobular2008} checked the $3\times3\times3$ cube and
the Hamiltonian cycles of the $3\times3\times4$ box. He proposed to prove ergodicity by
steering every path toward a fixed one, and explained why this does not yet give a proof;
two years later he noted that none existed even for a single
chain~\cite{jacobsenDemixingCompactPolymers2010}. Clisby~\cite{clisbyHamiltonianPathGeneratorWeb} calls the question an interesting open problem
and reports having no intuition about dimension three. The only proof we know of for a family
of boxes is Kazazi's, for the $2\times n$
ladder~\cite[Proposition~5.5]{kazaziReconfigurationHamiltonianCycles2025}. Nor is ergodicity
automatic. On the $3\times10$ knight graph, $96$ of the Hamiltonian paths cannot be reached
by backbites from a closed tour~\cite{knuthHamiltonianPathsCycles2025Web}, and there is a
simply connected polyomino whose Hamiltonian paths are not all connected by
backbites~\cite[Example~6.9]{kazaziReconfigurationHamiltonianCycles2025}.

We now state our main result. We think of a Hamiltonian path as a subgraph, so a path and its reversal are the same. As Mansfield points out~\cite{mansfieldUnbiasedSamplingLattice2006}, this
identification is needed. A backbite preserves the parity of the site at each position
along the path, so in a box with an even number of sites no sequence of backbites turns a
path with one orientation into a path with the opposite one. 

\begin{thm}\label{thm:main}
For positive integers $a$, $b$ and $c$, the
\emph{$a\times b\times c$ box} is the graph on the points $(i,j,k)$ of $\mathbb{Z}^3$
with $1\le i\le a$, $1\le j\le b$ and $1\le k\le c$, in which two points are adjacent when
they are at distance one. If $a,b\ge 6$ and $c$ is even then the
Hamiltonian paths of the $a\times b\times c$ box are connected by backbites.
\end{thm}

Permuting the coordinates gives an isomorphic graph, so the theorem applies to any box in which some side is even and the other two sides are at least six. In particular it covers every cube of even side $L\ge 6$. These include all six cubes, from
$L=6$ to $L=30$, on which Mansfield measured the correlation time of the
sampler~\cite{mansfieldUnbiasedSamplingLattice2006} and the cubes of even side
between $8$ and $64$ for which Jacobsen reports
data~\cite{jacobsenUnbiasedSamplingGlobular2008}.

Our theorem does not cover planar rectangles, boxes with two sides shorter than six, boxes such as the $6\times 7\times 3$ box in which no even side has both other sides at least six, or
boxes with an odd number of sites.  We have an A.I.\ version of a considerably more complicated argument which covers all of these cases; however, we have neither verified it by hand nor formalized it and do not present it here. We have not considered the case of periodic boundary conditions, the
setting of Mansfield's original melt
simulations~\cite{mansfieldMonteCarloStudies1982}, for which (as far as we know) ergodicity is still open~\cite{mansfieldUnbiasedSamplingLattice2006}. 

Past proofs of connectivity for Hamiltonian paths and cycles have come from the study of
reconfiguration
problems~\cite{itoComplexityReconfigurationProblems2011,vandenheuvelComplexityChange2013,nishimuraIntroductionReconfiguration2018},
and until now they have concerned planar grids, dense graphs and a few special classes of
graphs. In a rectangular grid in the plane, two local moves connect the Hamiltonian cycles
of grids with at most four rows and, in grids of any size, those of a restricted
class~\cite{nishatReconfigurationHamiltonianCycles2020}.
Nishat, Srinivasan and Whitesides treated restricted classes of Hamiltonian paths whose
ends are fixed at opposite
corners~\cite{nishat1complexStHamiltonian2023,nishatHamiltonianPathGraph2024}. Kazazi
removed the restrictions: pairs of switches on unit squares connect all the Hamiltonian
cycles of an $m\times n$ grid~\cite{kazaziReconfigurationHamiltonianCycles2026}, and
switches, pairs of switches and backbites together connect all of its Hamiltonian
paths~\cite[Theorem~5.9]{kazaziReconfigurationHamiltonianCycles2025}. For backbites alone,
besides the ladder, he proved connectivity for every graph that contains the square of a
Hamiltonian path~\cite{kazaziConnectivityReconfigurationGraph2026} and for every graph that
satisfies Ore's condition~\cite{kazaziBackbiteReconfigurationHamiltonian2026}, where the
connectivity was first obtained by a computer-assisted proof that is cited there. 

We note that a lattice box with more than twelve sites is in neither class. It is bipartite, while the square of a
path has triangles, and its degrees are at most six, while Ore's condition requires the
degrees of any two nonadjacent vertices to sum to at least the number of vertices. For Hamiltonian cycles, Kleer, Patel
and Stroh~\cite{kleerSwitchbasedMarkovChains2020} proved that switches of bounded size
suffice in a graph on $n$ vertices with minimum degree at least $n/2+7$, and
Takaoka~\cite{takaokaComplexityHamiltonianCycle2018} proved that switches connect the
Hamiltonian cycles of unit interval graphs and of bipartite permutation graphs. There are
also results in the other direction. Deciding whether two Hamiltonian cycles of a graph are
related by switches is
PSPACE-complete even under fairly strong hypotheses about the graph~\cite{takaokaComplexityHamiltonianCycle2018}, and there are graphs of
arbitrarily high connectivity whose Hamiltonian paths are not connected by
backbites~\cite{kazaziConnectivityReconfigurationGraph2026}.

In three dimensions we know of no earlier proof of connectivity for an infinite family of
boxes, for Hamiltonian paths or cycles, under any set of local moves. The reconfiguration
papers list the question as
open~\cite{nishat1complexStHamiltonian2023,kazaziReconfigurationHamiltonianCycles2025,kazaziReconfigurationHamiltonianCycles2026},
and Kazazi conjectures that backbites alone connect the Hamiltonian paths of every
rectangular box in dimension three or
more~\cite[Conjecture~6.17]{kazaziReconfigurationHamiltonianCycles2025}. \Cref{thm:main}
proves this conjecture for the three-dimensional boxes that it covers.

\section{Strong and Weak Reducers}\label{sec:reducers}

We now introduce two related classes of graphs: strong and weak reducers. It turns out to be important to distinguish between graphs where every Hamiltonian path can be transformed to any other by a sequence of backbites and graphs with the stronger property that we may connect Hamiltonian paths which share an endpoint by a sequence of Hamiltonian paths which keep the shared endpoint in place. In this case, we call the fixed endpoint the~\emph{root} and the other endpoint the~\emph{free end}, and a backbite in which the free end is the endpoint that moves is a~\emph{free-end backbite}. 

The cubic lattice is a bipartite graph and hence has a checkerboard coloring. We'll assume that this coloring is fixed for the remainder of the paper. Every box inherits the coloring and a Hamiltonian path must then alternate black and white vertices. If a box has an even number of vertices, this alternation forces its two color classes to have equal size, so in particular the endpoints of a Hamiltonian path of the box must be oppositely colored. 

\begin{defn}
	A box $S$ is a \emph{strong reducer} if
		\begin{enumerate}
			\item[(a)] at every root, the rooted Hamiltonian paths form a nonempty connected family under free-end backbites,

			\item[(b)] every vertex of the opposite color of the root occurs as the free end of some rooted path,

			\item[(c)] (strong cut property) if $S$ is an induced subgraph\footnote{We recall that ``$S$ is an~\emph{induced} subgraph of $G$'' is stronger than ``$S$ is a subgraph of $G$''. Any edge in $G$ joining vertices of $S$ must be an edge of $S$ as well. } of a graph $G$, and a Hamiltonian path of $G$ has at least one end in $S$ and more than one edge with exactly one endpoint in $S$, a sequence of backbites with pivots in $S$ reduces the number of such edges.
		\end{enumerate}
\end{defn}

Let $D$ be a rectangular grid, and let $[h]$ denote the path on $h$ vertices. We call $h$ the \textit{height} of the box $D\times[h]$. For boxes $S=D\times[h]$ and $W=D\times[k]$, write $WS$ for their concatenation $WS = D \times [k + h]$, identifying $W$ with $D \times [k]$ and $S$ with $D \times [k+1, \ldots, k+h]$. The edges between $S$ and $W$ in $WS$ join corresponding vertices on the contact faces of $S$ and $W$. Write $F_s$ for the contact face in $S$ and $F_w$ for the contact face in $W$. We write $x_s\in F_s$ and $x_w\in F_w$ for a pair of corresponding vertices. Additionally, we refer to edges of the form $x_s x_w$ as \textit{crossing edges}.

\begin{defn}
	A box $W=D\times[k]$ is a \emph{weak reducer with respect to $D$} if
		\begin{enumerate}
			\item[(a)] its Hamiltonian paths are connected by backbites, and
			\item[(b)] (weak cut property) for every $N=D\times[\ell]$ with even height $\ell$, for a Hamiltonian path of $WN$ with both ends in $W$ and more than one crossing edge, there is a sequence of backbites with pivots in $W$ decreasing the number of crossing edges.
		\end{enumerate}
\end{defn}

Observe that a strong reducer $D\times[h]$ is a weak reducer with respect to $D$, for the weak cut property of weak reducers follows from the strong cut property of strong reducers, and rooted connectivity for strong reducers, with the additional fact that every two opposite color vertices have a Hamiltonian path between them, proves connectivity of Hamiltonian paths for weak reducers. Here we use that the ends of a Hamiltonian path of a strong reducer are oppositely colored: by property (a) every vertex is an end of some Hamiltonian path, which cannot happen in a box with an odd number of vertices greater than one, where every Hamiltonian path has both ends in the larger color class.

\begin{lem}[Two-layer input]\label{lem:base}
	For $m,n\ge 6$, the box $D\times[2]$ of height $2$, where $D=[m]\times[n]$, is a strong reducer.
\end{lem}

This is quite difficult to prove and we only have a computer-assisted proof which involves the explicit enumeration of many possible cases. The appendix proves it, as \cref{thm:slab}. The proof there rests on \cref{lem:tiles}, which makes three statements about each of the eleven small graphs listed in \cref{tab:hyp}; these are checked by computer, as \cref{sec:checks} describes.

\section{Inductive Step}\label{sec:induction}

We now state the inductive step:

\begin{thm}\label{thm:weak-reducer-induction}
	Let $D$ be a rectangle with both sides at least two. If $S=D\times[h]$ is a strong reducer, $W=D \times[k]$ is a weak reducer with respect to $D$, and the heights $h$ and $k$ are both even, then the concatenated box $WS=D\times [k+h]$ is an even-height weak reducer with respect to $D$.
\end{thm}

The argument for this theorem began as an A.I.\ draft. The proofs given in this section were rewritten, reorganized, and checked by hand by the authors.

Throughout this section $S$, $W$, $h$ and $k$ are as in the theorem; in particular $h$ and $k$ are even. Since it is obvious that $h+k$ is even, to prove \cref{thm:weak-reducer-induction} we are left with showing two things:
that the Hamiltonian paths of $WS$ are connected
(\cref{prop:Hamiltonian-connectivity}), and that $WS$ has the weak cut
property (\cref{prop:cut}). 

We now start working towards~\cref{prop:Hamiltonian-connectivity}. We begin with some definitions. Let $H$ be a Hamiltonian path on $WS$ and $P$ be a Hamiltonian path on $S$. We say that $H$ is an \textit{extension} of a Hamiltonian path $Q$ on $W$ by $P$ if $H = Q, P$. In an extension, $Q$ is joined to $P$ by a crossing edge at one of its ends $x_w$, and we say that $H$ is an extension of $Q$ \textit{at} $x_w$, or that it is \textit{attached at} $x_w$. We say that $H$ is an \textit{insertion} of $P$ into a Hamiltonian path $Q$ on $W$ if $H = Q_1, P, Q_2$ and there is a single edge $e$ in the contact face of $W$ so that $Q_1, e, Q_2 = Q$; we then say that the insertion is \textit{at} the edge $e$. If $H$ is either an extension of or an insertion into $Q$, we say that $H$ is a \textit{lift} of $Q$.

\begin{lem}\label{lem:one-crossing}
	Any Hamiltonian path on $WS$ can be taken by a sequence of backbites to a Hamiltonian path with only one crossing edge. 
\end{lem}
\begin{proof}
	Let $H$ be a Hamiltonian path on $WS$ with more than one crossing edge. If some endpoint of $H$ lies in $S$, we apply the strong cut property of $S$ to obtain a new path $H'$ with fewer crossing edges. Otherwise, both endpoints of $H$ lie in $W$. Here, we apply the weak cut property of $W$ with $N=S$, which has even height, to obtain a new path $H'$ with fewer crossing edges. In either case, we end with a path with fewer crossing edges. Proceeding inductively, we obtain a Hamiltonian path $H^*$ on $WS$ related to $H$ via backbites, so that $H^*$ has one crossing edge.
\end{proof}

In other words, Lemma~\ref{lem:one-crossing} shows that all Hamiltonian paths $H$ are connected via backbite to some extension of a Hamiltonian path on $W$. 

\newcommand{\reducerboxes}{%
  \begin{scope}[line join=round]
    \fill[boxS!30] (-0.35,-0.1) -- (3.9,-0.1) -- (4.2,0.1) -- (-0.05,0.1) -- cycle;
    \draw[boxedge] (-0.35,-2.2) rectangle (3.9,-0.1);
    \draw[boxedge] (3.9,-2.2) -- (4.2,-2.0) -- (4.2,0.1) -- (3.9,-0.1);
    \draw[boxedge] (-0.35,-0.1) -- (-0.05,0.1) -- (4.2,0.1);
    \fill[boxS!55] (-0.35,1.1) rectangle (3.9,2.3);
    \fill[boxS!80] (3.9,1.1) -- (4.2,1.3) -- (4.2,2.5) -- (3.9,2.3) -- cycle;
    \fill[boxS!30] (-0.35,2.3) -- (3.9,2.3) -- (4.2,2.5) -- (-0.05,2.5) -- cycle;
    \draw[boxedge] (-0.35,1.1) rectangle (3.9,2.3);
    \draw[boxedge] (3.9,1.1) -- (4.2,1.3) -- (4.2,2.5) -- (3.9,2.3);
    \draw[boxedge] (-0.35,2.3) -- (-0.05,2.5) -- (4.2,2.5);
    \draw[boxedge,densely dashed] (-0.35,1.1) -- (-0.05,1.3) -- (4.2,1.3);
  \end{scope}}
\colorlet{boxS}{blue!14}
\tikzset{boxedge/.style={gray!70,line width=0.35pt}}

\begin{lem}\label{lem:sequence-lift}
    Let $Q$ and $Q'$ be Hamiltonian paths on $W$ related by a finite sequence of backbites, and let $H$ be a lift of $Q$. Then $H$ can be taken by backbites to a lift $H'$ of $Q'$.
\end{lem}

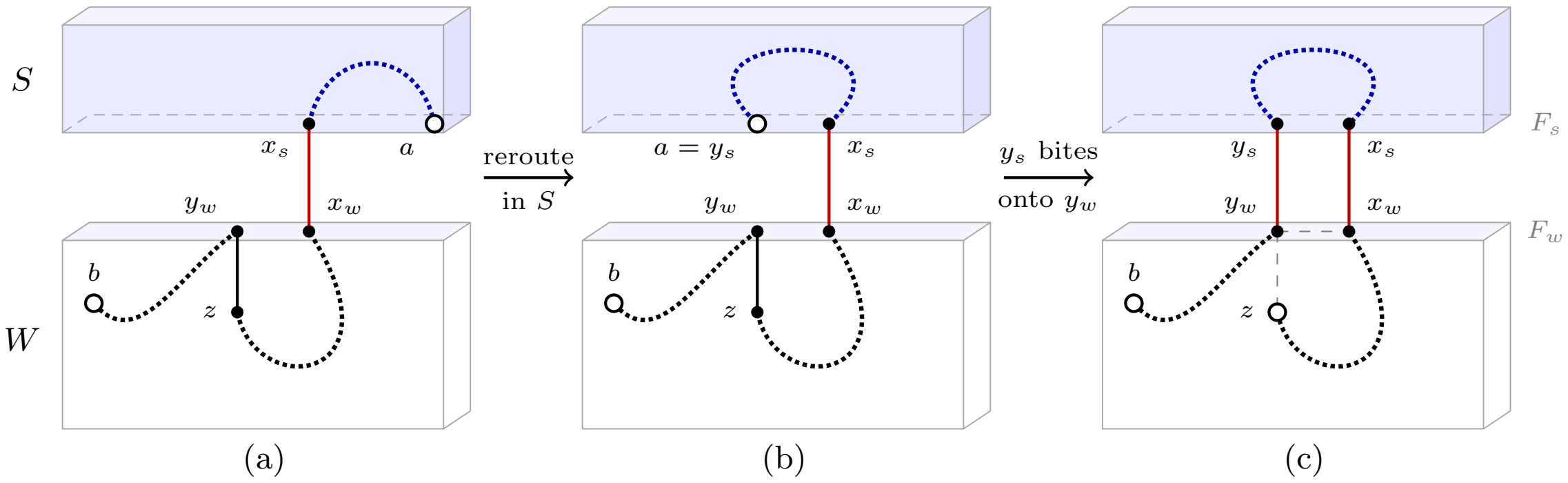
\begin{figure}[tb]
\centering
\begin{tikzpicture}[scale=0.86,
  vtx/.style={circle,fill,inner sep=1.2pt},
  endv/.style={circle,draw,thick,fill=white,inner sep=1.6pt},
  sub/.style={densely dotted,very thick},
  apath/.style={densely dotted,very thick,blue!70!black},
  cross/.style={thick,red!75!black},
  gone/.style={dashed,gray}]
\foreach \dx/\lab in {0/(a),5.8/(b),11.6/(c)}{
  \begin{scope}[xshift=\dx cm]
    \reducerboxes
    \node[font=\small] at (1.9,-2.55) {\lab};
  \end{scope}}
\node[font=\small] at (-0.8,1.7) {$S$};
\node[font=\small] at (-0.8,-1.2) {$W$};
\node[font=\scriptsize,gray] at (16.2,1.2) {$F_s$};
\node[font=\scriptsize,gray] at (16.2,0) {$F_w$};
\begin{scope}
  \draw[sub] (0,-0.8) .. controls (0.5,-1.4) and (1.0,-0.4) .. (1.6,0);
  \draw[thick] (1.6,0) -- (1.6,-0.9);
  \draw[sub] (1.6,-0.9) .. controls (1.8,-1.9) and (3.5,-1.7) .. (2.4,0);
  \draw[cross] (2.4,0) -- (2.4,1.2);
  \draw[apath] (2.4,1.2) .. controls (2.6,2.1) and (3.6,2.1) .. (3.8,1.2);
  \node[endv,label=above:{\scriptsize $b$}] at (0,-0.8) {};
  \node[vtx,label=above left:{\scriptsize $y_w$}] at (1.6,0) {};
  \node[vtx,label=left:{\scriptsize $z$}] at (1.6,-0.9) {};
  \node[vtx,label=above right:{\scriptsize $x_w$}] at (2.4,0) {};
  \node[vtx,label=below left:{\scriptsize $x_s$}] at (2.4,1.2) {};
  \node[endv,label=below left:{\scriptsize $a$}] at (3.8,1.2) {};
\end{scope}
\draw[->,thick] (4.35,0.6) -- (5.35,0.6) node[midway,above,font=\scriptsize] {reroute} node[midway,below,font=\scriptsize] {in $S$};
\begin{scope}[xshift=5.8cm]
  \draw[sub] (0,-0.8) .. controls (0.5,-1.4) and (1.0,-0.4) .. (1.6,0);
  \draw[thick] (1.6,0) -- (1.6,-0.9);
  \draw[sub] (1.6,-0.9) .. controls (1.8,-1.9) and (3.5,-1.7) .. (2.4,0);
  \draw[cross] (2.4,0) -- (2.4,1.2);
  \draw[apath] (2.4,1.2) .. controls (3.6,2.3) and (0.4,2.3) .. (1.6,1.2);
  \node[endv,label=above:{\scriptsize $b$}] at (0,-0.8) {};
  \node[vtx,label=above left:{\scriptsize $y_w$}] at (1.6,0) {};
  \node[vtx,label=left:{\scriptsize $z$}] at (1.6,-0.9) {};
  \node[vtx,label=above right:{\scriptsize $x_w$}] at (2.4,0) {};
  \node[vtx,label=below right:{\scriptsize $x_s$}] at (2.4,1.2) {};
  \node[endv,label=below left:{\scriptsize $a=y_s$}] at (1.6,1.2) {};
\end{scope}
\draw[->,thick] (10.15,0.6) -- (11.15,0.6) node[midway,above,font=\scriptsize] {$y_s$ bites} node[midway,below,font=\scriptsize] {onto $y_w$};
\begin{scope}[xshift=11.6cm]
  \draw[sub] (0,-0.8) .. controls (0.5,-1.4) and (1.0,-0.4) .. (1.6,0);
  \draw[gone] (1.6,0) -- (1.6,-0.9);
  \draw[gone] (1.6,0) -- (2.4,0);
  \draw[sub] (1.6,-0.9) .. controls (1.8,-1.9) and (3.5,-1.7) .. (2.4,0);
  \draw[cross] (1.6,0) -- (1.6,1.2);
  \draw[apath] (1.6,1.2) .. controls (0.4,2.3) and (3.6,2.3) .. (2.4,1.2);
  \draw[cross] (2.4,1.2) -- (2.4,0);
  \node[endv,label=above:{\scriptsize $b$}] at (0,-0.8) {};
  \node[vtx,label=above left:{\scriptsize $y_w$}] at (1.6,0) {};
  \node[endv,label=left:{\scriptsize $z$}] at (1.6,-0.9) {};
  \node[vtx,label=above right:{\scriptsize $x_w$}] at (2.4,0) {};
  \node[vtx,label=below right:{\scriptsize $x_s$}] at (2.4,1.2) {};
  \node[vtx,label=below left:{\scriptsize $y_s$}] at (1.6,1.2) {};
\end{scope}
\end{tikzpicture}
\caption{$y_w$ has a neighbor $y_s$ in $S$. (a) $H_0$, an extension of $Q_0$. (b) Move $a$ to $y_s$. (c) $+y_s y_w - y_wz$ gives $H_1$, an insertion into $Q_1$ at $x_wy_w$.}
\label{fig:lift}
\end{figure}

\begin{figure}[tb]
\centering
\begin{tikzpicture}[scale=0.86,
  vtx/.style={circle,fill,inner sep=1.2pt},
  endv/.style={circle,draw,thick,fill=white,inner sep=1.6pt},
  sub/.style={densely dotted,very thick},
  apath/.style={densely dotted,very thick,blue!70!black},
  cross/.style={thick,red!75!black},
  gone/.style={dashed,gray}]
\foreach \dx/\lab in {0/(a),5.8/(b),11.6/(c)}{
  \begin{scope}[xshift=\dx cm]
    \reducerboxes
    \node[font=\small] at (1.9,-2.55) {\lab};
  \end{scope}}
\node[font=\small] at (-0.8,1.7) {$S$};
\node[font=\small] at (-0.8,-1.2) {$W$};
\node[font=\scriptsize,gray] at (16.2,1.2) {$F_s$};
\node[font=\scriptsize,gray] at (16.2,0) {$F_w$};
\begin{scope}
  \draw[sub] (0,-0.5) .. controls (0.3,-1.8) and (1.3,-1.8) .. (1.6,-0.9);
  \draw[thick] (1.6,-0.9) -- (2.4,-0.9);
  \draw[sub] (2.4,-0.9) .. controls (3.3,-1.8) and (3.9,-0.3) .. (2.4,0);
  \draw[thick] (2.4,0) -- (1.6,0);
  \draw[cross] (1.6,0) -- (1.6,1.2);
  \draw[apath] (1.6,1.2) .. controls (1.9,2.1) and (3.3,2.1) .. (3.6,1.2);
  \node[endv,label=right:{\scriptsize $b$}] at (0,-0.5) {};
  \node[vtx,label=left:{\scriptsize $y$}] at (1.6,-0.9) {};
  \node[vtx,label=below:{\scriptsize $z$}] at (2.4,-0.9) {};
  \node[vtx,label=above right:{\scriptsize $t_w$}] at (2.4,0) {};
  \node[vtx,label=above left:{\scriptsize $x_w$}] at (1.6,0) {};
  \node[vtx,label=below left:{\scriptsize $x_s$}] at (1.6,1.2) {};
  \node[endv,label=below left:{\scriptsize $a$}] at (3.6,1.2) {};
\end{scope}
\draw[->,thick] (4.35,0.6) -- (5.35,0.6) node[midway,above,font=\scriptsize] {reroute $S$;} node[midway,below,font=\scriptsize] {$t_s$ bites $t_w$};
\begin{scope}[xshift=5.8cm]
  \draw[sub] (0,-0.5) .. controls (0.3,-1.8) and (1.3,-1.8) .. (1.6,-0.9);
  \draw[thick] (1.6,-0.9) -- (2.4,-0.9);
  \draw[sub] (2.4,-0.9) .. controls (3.3,-1.8) and (3.9,-0.3) .. (2.4,0);
  \draw[gone] (2.4,0) -- (1.6,0);
  \draw[cross] (2.4,0) -- (2.4,1.2);
  \draw[apath] (2.4,1.2) .. controls (3.4,2.3) and (0.6,2.3) .. (1.6,1.2);
  \draw[cross] (1.6,1.2) -- (1.6,0);
  \node[endv,label=right:{\scriptsize $b$}] at (0,-0.5) {};
  \node[vtx,label=left:{\scriptsize $y$}] at (1.6,-0.9) {};
  \node[vtx,label=below:{\scriptsize $z$}] at (2.4,-0.9) {};
  \node[vtx,label=above right:{\scriptsize $t_w$}] at (2.4,0) {};
  \node[endv,label=above left:{\scriptsize $x_w$}] at (1.6,0) {};
  \node[vtx,label=below left:{\scriptsize $x_s$}] at (1.6,1.2) {};
  \node[vtx,label=below right:{\scriptsize $t_s$}] at (2.4,1.2) {};
\end{scope}
\draw[->,thick] (10.15,0.6) -- (11.15,0.6) node[midway,above,font=\scriptsize] {$x_w$ bites} node[midway,below,font=\scriptsize] {onto $y$};
\begin{scope}[xshift=11.6cm]
  \draw[sub] (0,-0.5) .. controls (0.3,-1.8) and (1.3,-1.8) .. (1.6,-0.9);
  \draw[gone] (1.6,-0.9) -- (2.4,-0.9);
  \draw[thick] (1.6,-0.9) -- (1.6,0);
  \draw[sub] (2.4,-0.9) .. controls (3.3,-1.8) and (3.9,-0.3) .. (2.4,0);
  \draw[gone] (2.4,0) -- (1.6,0);
  \draw[cross] (2.4,0) -- (2.4,1.2);
  \draw[apath] (2.4,1.2) .. controls (3.4,2.3) and (0.6,2.3) .. (1.6,1.2);
  \draw[cross] (1.6,1.2) -- (1.6,0);
  \node[endv,label=right:{\scriptsize $b$}] at (0,-0.5) {};
  \node[vtx,label=left:{\scriptsize $y$}] at (1.6,-0.9) {};
  \node[endv,label=below:{\scriptsize $z$}] at (2.4,-0.9) {};
  \node[vtx,label=above right:{\scriptsize $t_w$}] at (2.4,0) {};
  \node[vtx,label=above left:{\scriptsize $x_w$}] at (1.6,0) {};
  \node[vtx,label=below left:{\scriptsize $x_s$}] at (1.6,1.2) {};
  \node[vtx,label=below right:{\scriptsize $t_s$}] at (2.4,1.2) {};
\end{scope}
\end{tikzpicture}
\caption{$y$ has no neighbor in $S$. (a) $H_0$, an extension of $Q_0$. (b) Move $a$ to $t_s$, then $+t_s t_w - t_wx_w$. (c) $+x_wy - yz$ gives $H_1$, an insertion into $Q_1$ at $x_wt_w$.}
\label{fig:lift-up}
\end{figure}
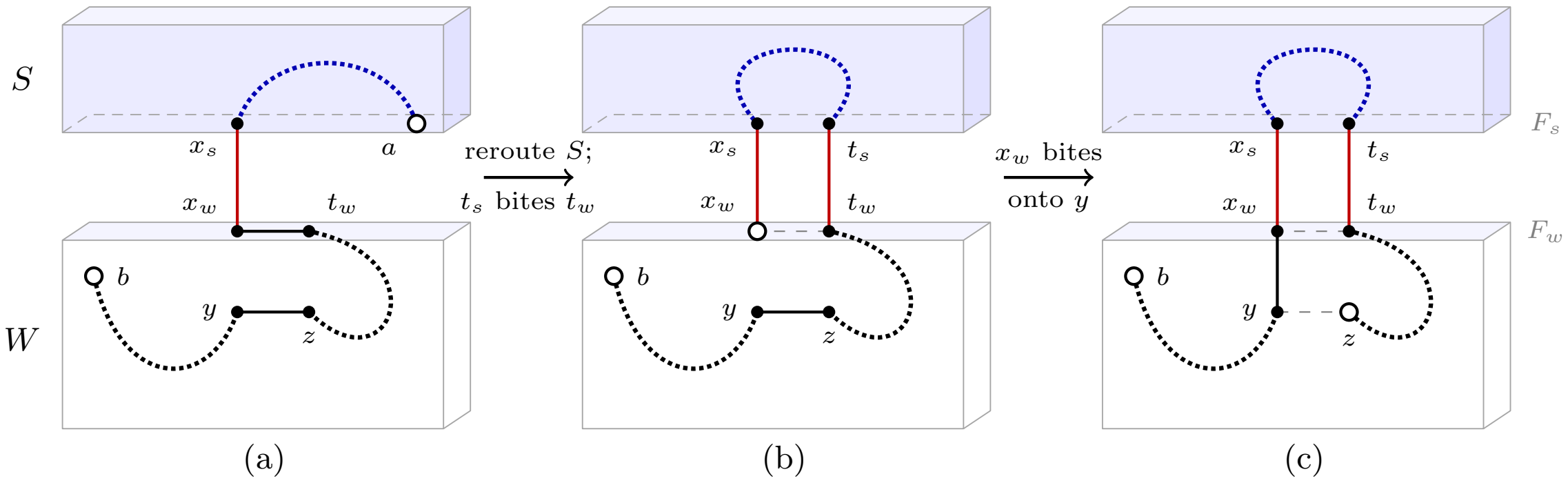

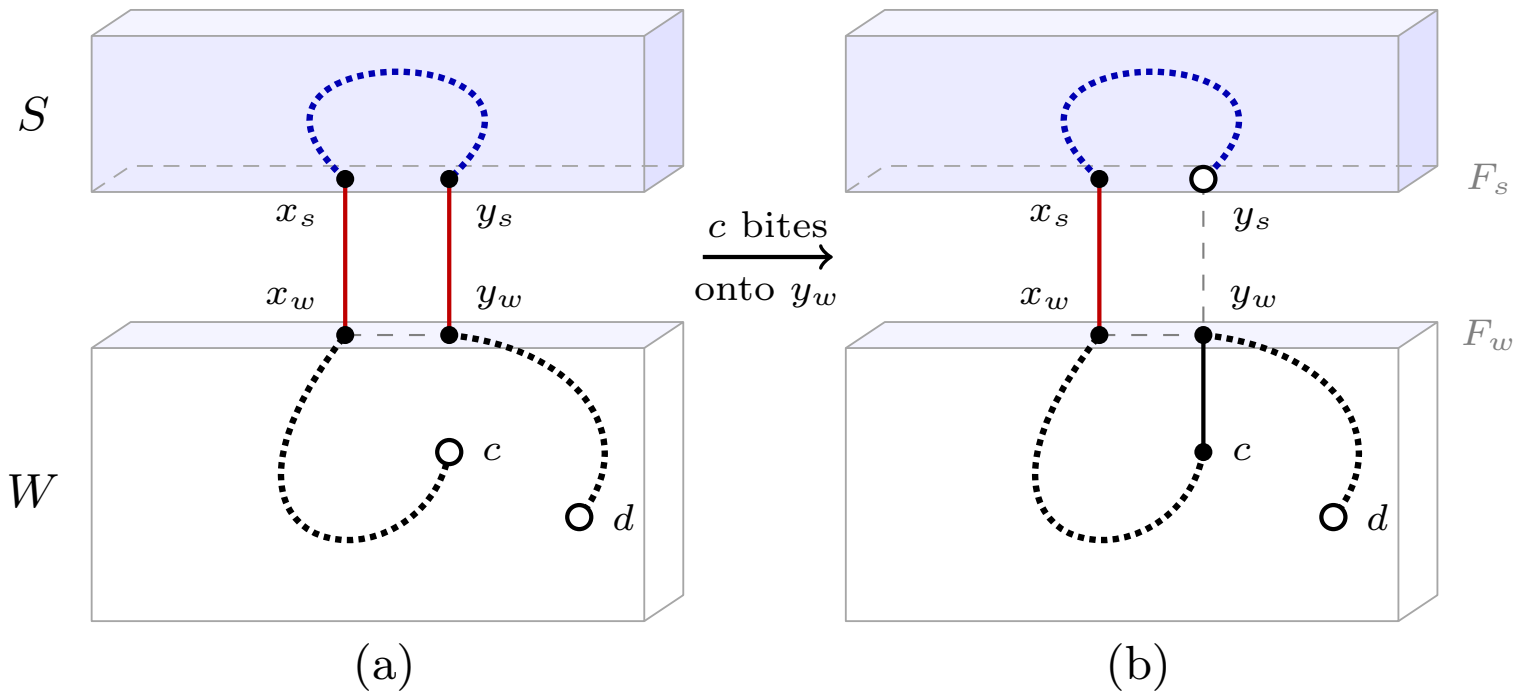
\begin{figure}[tb]
\centering
\begin{tikzpicture}[scale=0.86,
  vtx/.style={circle,fill,inner sep=1.2pt},
  endv/.style={circle,draw,thick,fill=white,inner sep=1.6pt},
  sub/.style={densely dotted,very thick},
  apath/.style={densely dotted,very thick,blue!70!black},
  cross/.style={thick,red!75!black},
  gone/.style={dashed,gray}]
\foreach \dx/\lab in {0/(a),5.8/(b)}{
  \begin{scope}[xshift=\dx cm]
    \reducerboxes
    \node[font=\small] at (1.9,-2.55) {\lab};
  \end{scope}}
\node[font=\small] at (-0.8,1.7) {$S$};
\node[font=\small] at (-0.8,-1.2) {$W$};
\node[font=\scriptsize,gray] at (10.4,1.2) {$F_s$};
\node[font=\scriptsize,gray] at (10.4,0) {$F_w$};
\begin{scope}
  \draw[sub] (2.4,-0.9) .. controls (2.2,-2) and (0.2,-1.8) .. (1.6,0);
  \draw[gone] (1.6,0) -- (2.4,0);
  \draw[cross] (1.6,0) -- (1.6,1.2);
  \draw[apath] (1.6,1.2) .. controls (0.4,2.3) and (3.6,2.3) .. (2.4,1.2);
  \draw[cross] (2.4,1.2) -- (2.4,0);
  \draw[sub] (2.4,0) .. controls (3.4,-0.1) and (3.9,-0.8) .. (3.4,-1.4);
  \node[endv,label=right:{\scriptsize $c$}] at (2.4,-0.9) {};
  \node[vtx,label=above left:{\scriptsize $x_w$}] at (1.6,0) {};
  \node[vtx,label=above right:{\scriptsize $y_w$}] at (2.4,0) {};
  \node[vtx,label=below left:{\scriptsize $x_s$}] at (1.6,1.2) {};
  \node[vtx,label=below right:{\scriptsize $y_s$}] at (2.4,1.2) {};
  \node[endv,label=right:{\scriptsize $d$}] at (3.4,-1.4) {};
\end{scope}
\draw[->,thick] (4.35,0.6) -- (5.35,0.6) node[midway,above,font=\scriptsize] {$c$ bites} node[midway,below,font=\scriptsize] {onto $y_w$};
\begin{scope}[xshift=5.8cm]
  \draw[sub] (2.4,-0.9) .. controls (2.2,-2) and (0.2,-1.8) .. (1.6,0);
  \draw[gone] (1.6,0) -- (2.4,0);
  \draw[cross] (1.6,0) -- (1.6,1.2);
  \draw[apath] (1.6,1.2) .. controls (0.4,2.3) and (3.6,2.3) .. (2.4,1.2);
  \draw[gone] (2.4,1.2) -- (2.4,0);
  \draw[thick] (2.4,-0.9) -- (2.4,0);
  \draw[sub] (2.4,0) .. controls (3.4,-0.1) and (3.9,-0.8) .. (3.4,-1.4);
  \node[vtx,label=right:{\scriptsize $c$}] at (2.4,-0.9) {};
  \node[vtx,label=above left:{\scriptsize $x_w$}] at (1.6,0) {};
  \node[vtx,label=above right:{\scriptsize $y_w$}] at (2.4,0) {};
  \node[vtx,label=below left:{\scriptsize $x_s$}] at (1.6,1.2) {};
  \node[endv,label=below right:{\scriptsize $y_s$}] at (2.4,1.2) {};
  \node[endv,label=right:{\scriptsize $d$}] at (3.4,-1.4) {};
\end{scope}
\end{tikzpicture}
\caption{The end $c$ bites $y_w$. (a) $H_0$, an insertion into $Q_0$ at $x_wy_w$. (b) $+cy_w - y_wy_s$ gives $H_1$, an extension of $Q_1$ attached at $x_w$.}
\label{fig:cut}
\end{figure}

\begin{proof}
	Let $Q_0$, $Q_1$ be related by a single backbite move on $W$, and let $H_0$ be a lift of $Q_0$. It suffices to show that $H_0$ can be taken by backbites to a lift $H_1$ of $Q_1$, as we can repeat this argument for every step in the sequence of backbites taking $Q$ to $Q'$. We show that $H_1$ is an extension of or an insertion into $Q_1$. We consider these as two cases.

	\begin{enumerate}
		\item[Case 1:] Suppose $H_0$ is an extension of $Q_0$. 

		In this case, $H_0$ has an endpoint $a$ in $S$ and $b$ in $W$. Let the terminal endpoint of $Q_0$ as it passes into $S$ be called $x_w$. If the move $Q_0 \to Q_1$ is a backbite at $b$, we perform the same backbite on $H_0$ to obtain $H_1$ and we are done.
		
		Otherwise, we have performed a backbite at $x_w$. Suppose $x_w$ bites at $y$, performing $+x_wy-yz$. We consider two cases. Either $y$ is a neighbor of some $y_s$ in $S$, or $y$ has no such neighbor.

		Suppose first $y$ is a neighbor of some $y_s \in S$, so that $y$ lies on $F_w$ and we write it as $y_w$. Let $x_s$ be the neighbor of $x_w$ in $S$. Since $H_0$ is an extension of $Q_0$, then $H_0 = Q_0, P$ for $P$ a Hamiltonian path on $S$ starting at $x_s$ and terminating at $a$.
		Now $x_s$ and $y_s$ are oppositely colored as they are joined by the path $x_s, x_w, y_w, y_s$ of three edges. Therefore, since $S$ is a strong reducer, we may root $P$ at $x_s$ and perform a series of free-end backbites bringing $a$ over to $y_s$. Applying the same backbites to $H_0$, we obtain part (b) of Figure \ref{fig:lift}. Performing the backbite $+y_s y_w - y_wz$, we arrive at a new Hamiltonian path $H_1$ which is an insertion into $Q_1$ at the edge $x_wy_w$.

		Now, suppose that $y$ is not adjacent to any vertex in $S$. Since $W$ is the product graph $D \times [k]$ and $x_w$ lies in the layer $k$, this means that $y$ is the unique neighbor of $x_w$ in the layer $k-1$. All other neighbors of $x_w$ in $W$ must lie in the layer $k$ and therefore on the contact face $F_w$. Also, $y$ is not the neighbor of $x_w$ along $Q_0$, by definition of backbite. So the neighbor $t_w$ of $x_w$ along $Q_0$ has a neighbor $t_s$ in $S$. The path $x_s, x_w, t_w, t_s$ has three edges, so $x_s$ and $t_s$ are oppositely colored, and as before we may root $P$ at $x_s$ and move it to a new Hamiltonian path on $S$ with free endpoint at the vertex $t_s$ by free-end backbites. We then perform the backbite $+t_s t_w - t_wx_w$ arriving at (b) in Figure \ref{fig:lift-up}. We observe now that $x_w$ is an endpoint of the new path. We perform the backbite $+x_wy - yz$. We arrive at $H_1$, and observe that $H_1$ is an insertion into $Q_1$ at the edge $x_wt_w$.

		\item[Case 2:] Suppose $H_0$ is an insertion into $Q_0$. 

		In this case the endpoints of $H_0$ both lie in $W$. Suppose that $H_0$ is an insertion at the edge $x_wy_w$, and let $x_s$ and $y_s$ be their neighbors in $S$. Perform the backbite taking us to $Q_1$. If this backbite does not attempt to delete the edge $x_wy_w$, then the resulting graph $H_1$ is an insertion at the same edge $x_wy_w$ and we're done.
		
		Otherwise, this backbite is of the form $+cy_w-y_wx_w$ where $c$ is an endpoint of $H_0$. Instead of deleting the edge $x_wy_w$ we delete the edge $y_wy_s$ (see Figure \ref{fig:cut}) to arrive at a graph $H_1$ which is an extension of $Q_1$ attached at $x_w$. \qedhere

	\end{enumerate}
\end{proof}

\begin{figure}[tb]
\centering
\begin{tikzpicture}[scale=0.86,
  vtx/.style={circle,fill,inner sep=1.2pt},
  endv/.style={circle,draw,thick,fill=white,inner sep=1.6pt},
  sub/.style={densely dotted,very thick},
  apath/.style={densely dotted,very thick,blue!70!black},
  aedge/.style={thick,blue!70!black},
  cross/.style={thick,red!75!black},
  gone/.style={dashed,gray}]
\foreach \dx/\lab in {0/(a),5.8/(b),11.6/(c)}{
  \begin{scope}[xshift=\dx cm]
    \reducerboxes
    \node[font=\small] at (1.9,-2.55) {\lab};
  \end{scope}}
\node[font=\small] at (-0.8,1.7) {$S$};
\node[font=\small] at (-0.8,-1.2) {$W$};
\node[font=\scriptsize,gray] at (16.2,1.2) {$F_s$};
\node[font=\scriptsize,gray] at (16.2,0) {$F_w$};
\begin{scope}
  \draw[sub] (0.8,0) .. controls (0.5,-1.8) and (3.1,-1.8) .. (2.8,0);
  \draw[apath] (2.8,1.2) .. controls (2.4,1.65) and (2.0,1.65) .. (1.6,1.2);
  \draw[apath] (0.8,1.2) .. controls (0.0,2.4) and (3.9,2.45) .. (3.6,1.2);
  \draw[aedge] (1.6,1.2) -- (0.8,1.2);
  \draw[cross] (2.8,0) -- (2.8,1.2);
  \draw[gone] (2.8,1.2) -- (3.6,1.2);
  \node[endv,label=above left:{\scriptsize $v_w$}] at (0.8,0) {};
  \node[vtx,label=above right:{\scriptsize $u_w$}] at (2.8,0) {};
  \node[vtx,label=below left:{\scriptsize $v_s$}] at (0.8,1.2) {};
  \node[vtx,label=below right:{\scriptsize $y$}] at (1.6,1.2) {};
  \node[vtx,label=below left:{\scriptsize $u_s$}] at (2.8,1.2) {};
  \node[endv,label=below left:{\scriptsize $t$}] at (3.6,1.2) {};
\end{scope}
\draw[->,thick] (4.35,0.6) -- (5.35,0.6) node[midway,above,font=\scriptsize] {$v_w$ bites} node[midway,below,font=\scriptsize] {onto $v_s$};
\begin{scope}[xshift=5.8cm]
  \draw[sub] (0.8,0) .. controls (0.5,-1.8) and (3.1,-1.8) .. (2.8,0);
  \draw[apath] (2.8,1.2) .. controls (2.4,1.65) and (2.0,1.65) .. (1.6,1.2);
  \draw[apath] (0.8,1.2) .. controls (0.0,2.4) and (3.9,2.45) .. (3.6,1.2);
  \draw[gone] (1.6,1.2) -- (0.8,1.2);
  \draw[cross] (2.8,0) -- (2.8,1.2);
  \draw[cross] (0.8,0) -- (0.8,1.2);
  \draw[gone] (2.8,1.2) -- (3.6,1.2);
  \node[vtx,label=above left:{\scriptsize $v_w$}] at (0.8,0) {};
  \node[vtx,label=above right:{\scriptsize $u_w$}] at (2.8,0) {};
  \node[vtx,label=below left:{\scriptsize $v_s$}] at (0.8,1.2) {};
  \node[endv,label=below right:{\scriptsize $y$}] at (1.6,1.2) {};
  \node[vtx,label=below left:{\scriptsize $u_s$}] at (2.8,1.2) {};
  \node[endv,label=below left:{\scriptsize $t$}] at (3.6,1.2) {};
\end{scope}
\draw[->,thick] (10.15,0.6) -- (11.15,0.6) node[midway,above,font=\scriptsize] {$t$ bites} node[midway,below,font=\scriptsize] {onto $u_s$};
\begin{scope}[xshift=11.6cm]
  \draw[sub] (0.8,0) .. controls (0.5,-1.8) and (3.1,-1.8) .. (2.8,0);
  \draw[apath] (2.8,1.2) .. controls (2.4,1.65) and (2.0,1.65) .. (1.6,1.2);
  \draw[apath] (0.8,1.2) .. controls (0.0,2.4) and (3.9,2.45) .. (3.6,1.2);
  \draw[gone] (1.6,1.2) -- (0.8,1.2);
  \draw[gone] (2.8,0) -- (2.8,1.2);
  \draw[cross] (0.8,0) -- (0.8,1.2);
  \draw[aedge] (2.8,1.2) -- (3.6,1.2);
  \node[vtx,label=above left:{\scriptsize $v_w$}] at (0.8,0) {};
  \node[endv,label=above right:{\scriptsize $u_w$}] at (2.8,0) {};
  \node[vtx,label=below left:{\scriptsize $v_s$}] at (0.8,1.2) {};
  \node[endv,label=below right:{\scriptsize $y$}] at (1.6,1.2) {};
  \node[vtx,label=below left:{\scriptsize $u_s$}] at (2.8,1.2) {};
  \node[vtx,label=below left:{\scriptsize $t$}] at (3.6,1.2) {};
\end{scope}
\end{tikzpicture}
\caption{(a) An extension at $u_w$, with $t$ adjacent to $u_s$. (b) $+v_wv_s - v_s y$. (c) $+tu_s - u_s u_w$ gives an extension at $v_w$.}
\label{fig:move}
\end{figure}
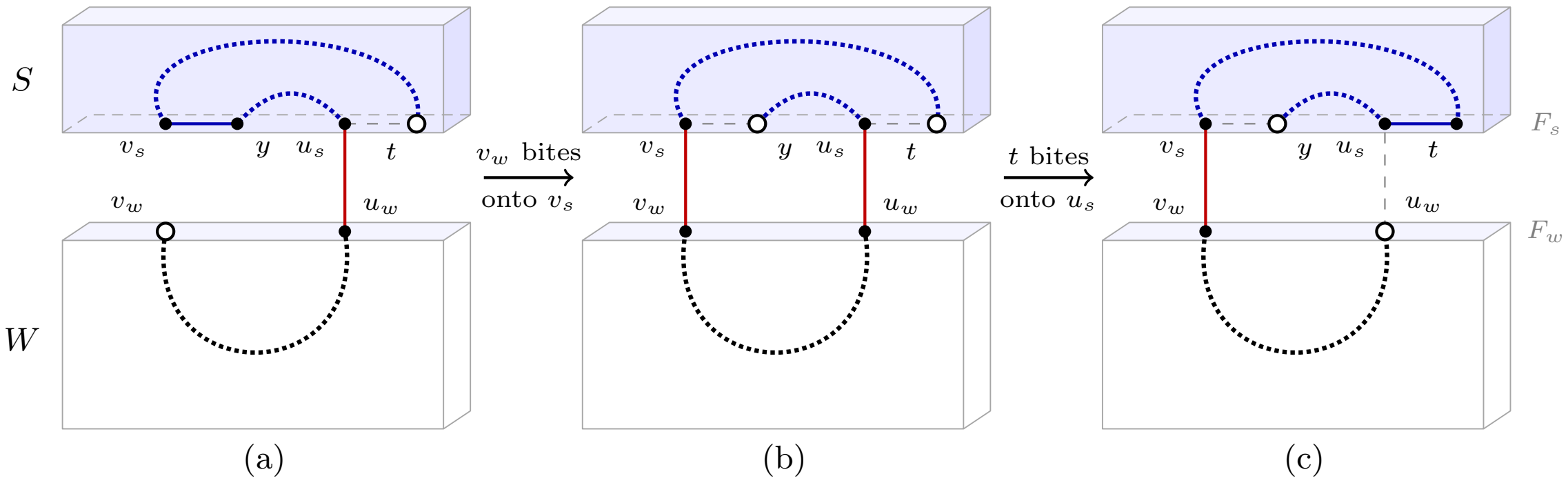

\begin{lem}\label{lem:switch}
	Let $T$ be a Hamiltonian path on $W$ whose ends $u_w,v_w$ both lie on $F_w$. Then any extension of $T$ at $u_w$ can be taken by backbites to an extension of $T$ at $v_w$.
\end{lem}
\begin{proof}
	Let $H$ be an extension of $T$ at $u_w$. Pick a neighbor $t$ of $u_s$ in $S$. Since $D$ has width and length at least $2$, then we may choose $t \neq v_s$. For $H = T, P$, root $P$ at $u_s$. Since $S$ is a strong reducer, and $t, u_s$ are oppositely colored, we may apply free-end backbites to $P$ to obtain a path $P'$ with endpoint at $t$. So, $H$ is connected by backbites to $H' = T, P'$. Thus, without loss of generality we fall into Figure \ref{fig:move}. Let $y$ be the neighbor of $v_s$ along $P'$ on the side of $u_s$. Applying the sequence of backbites $+v_wv_s - v_s y$ and $+tu_s - u_s u_w$, we obtain a Hamiltonian path extending $T$ at $v_w$.
\end{proof}

\begin{lem}\label{lem:cycle}
	There is a Hamiltonian cycle $K$ on $W$ that visits all vertices of $F_w$ in one consecutive stretch $f_1,\ldots,f_r$, where $r$ is the number of vertices of $D$. The only edges of $K$ with both ends on $F_w$ are $e_i=f_if_{i+1}$ for $1\le i<r$.
\end{lem}
\begin{proof}
	The construction procedure is illustrated in~\autoref{fig:cycle}. Take the points of $D = [a] \times [b]$ with their ordinary $(i, j)$ labeling. Take any Hamiltonian path in the rectangle $D$ which starts in the lower left corner $(1,1)$, and has second vertex $(2,1)$, such as the ``snake'' in the figure, and consider $k$ copies of this path embedded in $D \times [k]$, with lattice points $(i, j, \ell)$. 
	
	Connect each vertex of the form $(1, 1, \ell)$ to its grid neighbor $(1, 1, \ell + 1)$ for $1 \le \ell \le k-1$, and delete the horizontal edge joining $(1, 1, \ell)$ to $(2,1,\ell)$ for $2 \le \ell \le k-1$. Let $(p, q)$ be the last vertex of the path; it is neither $(1,1)$ nor $(2,1)$, since $D$ has at least four vertices. Then, connect $(p, q, \ell)$ to $(p, q, \ell+1)$ for $\ell$ odd with $\ell<k$, and connect $(2,1,\ell)$ to $(2,1,\ell+1)$ for $\ell$ even with $\ell < k$. 
	
	Since $k$ is even, the resulting graph $K$ is a Hamiltonian cycle. To see this, start at $(1,1,1)$, follow the path in layer $1$ to its last vertex $(p,q,1)$, and climb to $(p,q,2)$. In each even layer $\ell<k$ we arrive at $(p,q,\ell)$ and follow the path backwards; it stops at $(2,1,\ell)$, because the edge to $(1,1,\ell)$ has been deleted, and we climb to $(2,1,\ell+1)$. In each odd layer $\ell>1$ we arrive at $(2,1,\ell)$, follow the path forwards to $(p,q,\ell)$, and climb to $(p,q,\ell+1)$. Because $k$ is even, we arrive in the top layer at $(p,q,k)$ and follow the path backwards, and there the first edge has not been deleted, so we reach $(1,1,k)$. (When $k=2$ there are no layers between the first and the top one, and we pass directly from layer $1$ to the top layer.) The column $(1,1,k), (1,1,k-1), \ldots, (1,1,1)$ then returns us to the start, passing through the vertices $(1,1,\ell)$ with $1<\ell<k$, which are the only ones not yet visited. Every edge of the graph has been used, so the graph is this cycle. The edges of $K$ in the layer $\ell=k$, which is the contact face $F_w$ of $W$, are exactly those of the path we began with, so $K$ visits the vertices of $F_w$ in one consecutive stretch, as needed.
\end{proof}

\input{figures/cycle}

\begin{lem}\label{lem:hub}
  Let $K$ be the cycle constructed in~\cref{lem:cycle} and $\mathcal E$ be the set of Hamiltonian paths in $WS$ which are extensions of the Hamiltonian paths $K-e_i$ (for $1\le i<r$) at either end of the missing edge $e_i$. 	
  \begin{enumerate}
		\item[(i)] The paths in $\mathcal E$ are connected by backbites.
		\item[(ii)] Every extension of a Hamiltonian path on $W$ can be taken by backbites to a path in $\mathcal E$.
	\end{enumerate}
\end{lem}
Figure~\ref{fig:cycle} shows the construction of $K$ in an example, and one path of $\mathcal E$.

\begin{proof}
	For (i), for $1\le i<r$ and $f$ one of the two ends $f_i, f_{i+1}$ of $e_i$, write $(f,e_i)$ for the family of extensions of $K-e_i$ at $f$. Each path in $(f,e_i)$ takes the form $K-e_i, P$ for $P$ Hamiltonian in $S$ and rooted at the vertex of $F_s$ corresponding to $f$. By property (a) of strong reducers, all such paths $P$ are connected by free-end backbites, so the family $(f, e_i)$ is connected. Both ends $f_i, f_{i+1}$ of $K-e_i$ lie on $F_w$, so by \cref{lem:switch} the families $(f_i,e_i)$ and $(f_{i+1},e_i)$ are connected. Finally, for $1<i<r$ the backbite $+e_i-e_{i-1}$, in which the end $f_{i+1}$ bites onto $f_i$, moves a path from $(f_i, e_i)$ to $(f_i, e_{i-1})$. These moves link the families in the order $(f_1,e_1), (f_2,e_1), (f_2,e_2), (f_3,e_2), \ldots, (f_r,e_{r-1})$, so all paths in $\mathcal E$ are connected by backbites.

	For (ii), let $H$ be an extension of a Hamiltonian path $Q$ on $W$. By property (a) of weak reducers there is a sequence of backbites taking $Q$ to $K-e_1$. Lifting it with \cref{lem:sequence-lift}, we take $H$ to a lift $H'$ of $K-e_1$. If $H'$ is an extension, then $H'\in\mathcal E$. Otherwise $H'$ is an insertion into $K-e_1$ at an edge of $K-e_1$ on $F_w$, which by \cref{lem:cycle} is $e_j$ for some $1<j<r$. Then $H'+e_1$ is a Hamiltonian cycle on $WS$. Observe that $H'+e_1-uf_1$, where $u$ is the neighbor of $f_1$ along $H'$, slides the gap over to the edge $uf_1$. We may repeat this slide to move the gap around the cycle $H'+e_1$, until we land on the crossing edge at $f_{j+1}$. The resulting path is $K-e_j$ followed by a path $P$ rooted at the vertex of $F_s$ corresponding to $f_j$. In other words, we obtain an extension of $K-e_j$ at $f_j$, which lies in $\mathcal E$.
\end{proof}

\begin{prop}\label{prop:Hamiltonian-connectivity}
	The Hamiltonian paths on $WS$ are connected by backbites.
\end{prop}
\begin{proof}
	By \cref{lem:one-crossing}, any Hamiltonian path on $WS$ can be taken to a path with a single crossing edge, which is an extension of a path on $W$. By \cref{lem:hub}(ii) this can be taken to a path in $\mathcal E$, and by \cref{lem:hub}(i) all such paths are connected. Since backbites are reversible, any two Hamiltonian paths on $WS$ are connected.
\end{proof}

The second part of the proof is much easier.

\begin{prop}\label{prop:cut}
$WS$ has the weak cut property.
\end{prop}
\begin{proof}
	Let $N=D\times[\ell]$ have even height, and let $H$ be a Hamiltonian path on $WSN$ with both ends in $WS$. Since $H$ visits $N$, it has at least two crossing edges between $N$ and $WS$, all of which are $N$--$S$ edges. We use two moves, both with pivots in $WS$.

		\begin{enumerate}
			\item[Move 1:] If an end lies in $S$, take $G=WSN$. The path $H$ has at least two $N$--$S$ crossing edges, so it has more than one edge with exactly one endpoint in $S$. The strong cut property of $S$ then gives a sequence of backbites, each with pivot in $S$, reducing the number of such edges, which are the $W$--$S$ and $N$--$S$ crossing edges of $H$.

			\item[Move 2:] If both ends lie in $W$, write $WSN=W(SN)$. The edges between $W$ and $SN$ are exactly the crossing edges from $S$ to $W$, and $H$ has at least two of them, since both of its ends lie in $W$ and it visits $S$. The box $SN$ has even height, so the weak cut property of $W$ gives a sequence of backbites, with pivots in $W$, reducing the number of these edges.
		\end{enumerate}

	Repeatedly apply Move 1 if it is available, and Move 2 otherwise, and stop at the first backbite that deletes an $N$ to $S$ crossing edge. Until then, no new crossing edge is added between $N$ and $WS$. Indeed, both ends of the path stay in $WS$ until we stop: they begin there, and a move $+xy-yz$ makes $z$ a new end by deleting the edge $yz$ at a pivot $y$ in $WS$, so $z$ lies in $N$ only if $yz$ is an $N$ to $S$ crossing edge, which is the deletion at which we stop. So every chosen endpoint $x$ and pivot vertex $y$ are contained in $WS$, the move $+xy-yz$ only adds edges inside $WS$, and hence it can introduce no new edges incident to any vertex of $N$. In addition, if an $N$ to $S$ crossing edge is not removed, then each completed Move 1 or Move 2 strictly decreases the number of $S$ to $W$ crossing edges. Since there is a finite number of such edges, after a finite number of applications of Move 1 and Move 2, some backbite must delete an $N$ to $S$ crossing edge. Since no $N$ to $S$ crossing edge was added, this decreases the number of crossing edges between $N$ and $WS$, using only pivots in $WS$. In particular, $WS$ satisfies the weak cut property.
\end{proof}

\begin{proof}[Proof of \cref{thm:weak-reducer-induction}]
	By \cref{prop:Hamiltonian-connectivity} the Hamiltonian paths of $WS$ are connected, and by \cref{prop:cut} $WS$ has the weak cut property. So $WS$ is a weak reducer with respect to $D$.
\end{proof}

We can now show that the Hamiltonian paths of $[a] \times [b] \times [c]$ are connected by backbites if $a, b \ge 6$ and $c$ is even.

\begin{proof}[Proof of \cref{thm:main}]
	Take $D=[a]\times[b]$. We now show that $D \times [c]$ is a weak reducer with respect to $D$, and thus has a connected space of Hamiltonian paths. We proceed via induction on the even number $c$. For our base case $c=2$, we observe that, by \cref{lem:base}, $D \times [2]$ is a strong reducer and hence a weak reducer with respect to $D$. Suppose now that $c\ge 4$ and that $D \times [c-2]$ is a weak reducer with respect to $D$. Then, since the heights $2$ and $c-2$ are both even, the concatenation $(D \times [c-2])(D \times [2]) = D \times [c]$ is a weak reducer with respect to $D$ by application of Theorem \ref{thm:weak-reducer-induction}. In particular, $D \times [c]$ has a connected space of Hamiltonian paths under backbite.
\end{proof}

\section{Conclusions and Future Directions}

Our primary interest in the backbiting algorithm is in physics; we want to use it to analyze the geometry and topology of Hamiltonian cycles in rectangular boxes as a model of fully condensed ring polymers by sampling Hamiltonian paths using a Markov chain with a desired stationary distribution and extracting cycles when the endpoints of the path happen to be neighbors. We intend to pursue this in forthcoming work with Enrico Fornasa and Cristian Micheletti. For those purposes, the theorem above is entirely satisfactory---there are no Hamiltonian cycles in odd volume boxes, very small boxes are unlikely to be physically relevant, and Hamiltonian cycles in long even-volume tubes with small cross sections have already been studied very effectively elsewhere with transfer matrix methods~\cite{beatonPolygonsRestrictedGeometries2016,beatonCharacterisingKnottingProperties2018,beatonKnottingStatisticsPolygons2019}. 

However, it would still be interesting from a purely mathematical point of view to have a simple argument for Hamiltonian paths on odd-volume boxes, or even slabs with even volume but small odd height. As noted in the introduction, we believe Hamiltonian path connectivity under backbites to be true for all rectangular boxes and have an A.I.\ output proof of this statement. We have not yet put it in a human-understandable form.

As we discuss in \cref{app:slabs}, we have a Lean~4 formalization of the mathematics that reduces the statement that the $[a] \times [b] \times [2]$ slab with $a, b \geq 6$ is a strong reducer to a series of finite checks. It is distributed with our replication bundle~\cite{slabreplication}. We do not (yet) have a Lean~4 formalization of the finite checks themselves; they depend on the correctness of computer programs which could contain errors. It would be even better to have an argument (formal or informal) which does not depend on computer checks at all. 

\ack{We would like to thank Enrico Fornasa and Cristian Micheletti for introducing us to the Mansfield backbite and for many very helpful conversations. Erez Lieberman Aiden, Guy Nir, Dimos Gkountaroulis, Gabrielle S.\ Dewson, Victoria Flores, Angel Mendieta, Jessica Alsing, Aditi Singh, David Weisz, Dreyanah Fox, Katharine Yao, Yu-Hsiu Wang, Aviva Presser Aiden, De Witt L.\ Sumners, Vin\'{\i}cius Contessoto, Jos\'e N.\ Onuchic and Ronaldo J.\ Oliveira got us interested in compact globules and were a source of fascinating conversations and conjectures throughout this project. Buks Janse van Rensburg, Neal Madras, Chris Soteros, Andrew Rechnitzer and Stuart Whittington inspired us to pay more attention to lattice models. We are particularly grateful to SISSA for hosting one of us (Cantarella) during July 2026 and to UTMB for hosting both of us during December 2026. OpenAI and Anthropic provided support to this project by facilitating access to Claude and GPT models. This study was supported in part by resources and technical expertise from the Georgia Advanced Computing Resource Center, a partnership between the University of Georgia's Office of Research and Office of the Vice President for Information Technology.

\smallskip\noindent
\textit{AI disclosure.} The first versions of the arguments in this paper were obtained with substantial assistance from Astra 6.3 and GPT-6 Codex (OpenAI) and from Claude Opus 5.5, Claude Opus 5.6 and Claude Fable 5.2 (Anthropic), used through Claude Code. The authors rewrote, reorganized and checked by hand the proof of the inductive step, as described in \cref{sec:induction}. The proof of \cref{thm:slab} and the Lean~4 formalization were written with the assistance of these models, and the programs that check \cref{lem:tiles} were written by Astra 6.3; \cref{app:slabs} describes what has and what has not been verified. Claude Code also assisted with literature search, with the figures, with checking the text for errors, and with drafting and proofreading. The authors take full responsibility for the content of the manuscript.}

\bibliographystyle{iopart-num-doi}
\bibliography{references,extra}

\appendix
\crefalias{section}{appendix}
\crefalias{subsection}{subappendix}
\section{The two-layer input}\label{app:slabs}

The purpose of this appendix is to prove the following theorem. The proof relies on \cref{lem:tiles}, a statement about eleven small graphs, which we check by computer.

\begin{thm}\label{thm:slab}
	For $m,n\ge6$, the height $2$ slab $D\times[2]$, where $D=[m]\times[n]$, is a strong reducer.
\end{thm}

The proof works with three conditions on a graph $X$. We state them informally here and define them below.
\begin{itemize}
	\item \emph{The cut condition.} If a Hamiltonian path of a larger graph has its free end in $X$ and more than one crossing edge, then free-end backbites with pivots in $X$ can reduce the number of crossing edges.

	\item \emph{Rooted connectivity.} There are Hamiltonian paths of $X$ with a given root, and free-end backbites connect all of them. We also need a stronger form, \emph{strong rooted connectivity}, in which we can choose which edge the path uses at certain vertices.

	\item \emph{Contact changes.} Attach a new vertex $p$ to two vertices $u$ and $v$ of $X$. Free-end backbites can take a path that has free end $p$, enters $X$ at $u$ and covers $X$ to one that enters $X$ at $v$ instead, with the same root.
\end{itemize}

The first two conditions taken together on a graph $X$ give us the strong reducer property (\cref{prop:strongcut}). The third condition is used in \cref{sec:glue,sec:tree} to show that the cut condition and rooted connectivity are preserved when joining graphs together. The proof assumes that the cut condition, rooted connectivity, and contact changes hold on $11$ ``tile graphs,'' and then uses pasting and gluing arguments to show that $2\times m\times n$ graphs, where we write the height first, are strong reducers for $m, n \ge 6$.

\emph{What has and has not been verified.} \Cref{lem:tiles} makes three statements about each of the eleven tiles, thirty-three in all, and these are the only part of the proof of \cref{thm:main} that relies on a computation. No computation is made on a graph larger than a tile with one vertex added. The code in the replication files~\cite{slabreplication} was written by the A.I.\ model Astra 6.3 at persistent effort. The independent verification of the code, and the build for the replication bundle~\cite{slabreplication}, were done by two independent Astra 6.3 agents at xhigh effort. The two programs were written separately, but both use the same mathematical reductions to shorten the searches, and neither program has been formally verified. So \cref{lem:tiles} depends on the correctness of these reductions and of the programs. The deduction of \cref{thm:slab} from \cref{lem:tiles} uses no computation. Besides the proof given here, the replication files~\cite{slabreplication} contain a Lean~4 proof that the thirty-three statements of \cref{lem:tiles} imply \cref{thm:slab}. The Lean~4 verification was built by Astra 6.3 on xhigh effort. It was then adversarially reviewed in a loop by Astra 6.3 on xhigh, until it found no build issues, and found no deviations from the written appendix proofs. It was also reviewed by Claude Opus 5.6 agents. The thirty-three statements themselves have not been formalized.

\subsection{Crossing edges and free ends}\label{sec:cut}

Let $X$ be a graph with a $2$-coloring of equal sized color classes. Suppose that $X$ is an induced subgraph of a graph $G$. We generalize the notion of crossing edges to those passing from $X$ to $G \setminus X$. For a rooted Hamiltonian path $H$ on $G$, a \emph{free-end backbite in $X$} is a free-end backbite $+xy-yz$ with pivot $y\in X$.

\begin{rem}\label{rem:backbite-in-X}
	Suppose $H$ is a rooted path of $G$ taking the form $v_0, \ldots, v_i = \rho, \ldots, v_n = x$, where $x$ is the free end, $x$ lies in $X$, $\rho$ lies in $X$, and none of $v_0,\ldots,v_{i-1}$ lie in $X$. Suppose we perform a free-end backbite in $X$, taking the form $H + xy - yz$. Observe that
	\begin{enumerate}
		\item $xy$ is an edge of $X$,
		\item if $yz$ is in $X$, then there is no change in the crossing edges, the new free end remains in $X$, and has the same color as $x$, and $\rho$ is still the first vertex of $X$ visited,
		\item otherwise, $yz$ is a crossing edge, and we strictly reduce the number of crossing edges.
	\end{enumerate}
	Moreover, $H$ has more than one crossing edge exactly when it returns to $X$ after leaving it.
\end{rem}

Also, throughout we will be assuming that $X$ is endowed with a $2$-coloring, whose colors we call black and white. Additionally, for a Hamiltonian path $H$ on $X$, since the vertices of $H$ span $X$, in particular $H$ alternates colors on each vertex. Since $X$ has equal sized color classes, the endpoints of $H$ must be oppositely colored. We use this fact repeatedly.

\begin{defn}[Cut condition]\label{def:cut}
	Let $\rho\in X$, and let $h$ be black or white. We say that $X$ satisfies the \emph{cut condition at $\rho$} for color $h$ if the following holds for every graph $G$ containing $X$ as an induced subgraph. Let $H$ be a rooted Hamiltonian path of $G$ with more than one crossing edge, whose free end lies in $X$ and has color $h$, and whose first vertex in $X$ is $\rho$. Then some sequence of free-end backbites in $X$ reduces the number of crossing edges of $H$. If we do not name $\rho$, we require this at every $\rho\in X$, of either color.
\end{defn}

If a graph $X$ satisfies the cut condition for every choice of color $h$ and every choice of $\rho$, then $X$ has the strong cut property (c). We say that $X$ has \emph{rooted connectivity at $\rho$} if the Hamiltonian paths of $X$ rooted at $\rho$ form a nonempty connected family under free-end backbites.

\begin{lem}\label{lem:expose}
	Take $\rho$ in $X$, and let $h$ be the opposite color to that of $\rho$. Suppose $X$ satisfies the cut condition at $\rho$ for color $h$. Then every Hamiltonian path of $X$ rooted at $\rho$ can be taken by free-end backbites to one with free end $w$, for each vertex $w$ of color $h$.
\end{lem}
\begin{proof}
	Let $P$ be a Hamiltonian path of $X$ rooted at $\rho$. Its free end has color $h$. Suppose $w$ is not the free end, and let $wb$ be an edge of $P$. Construct a new graph $G = X + wc + bc$, where $c$ is a new vertex. Observe that $X$ is induced in $G$. Produce a new path $P'$ on $G$ by taking $P' = P-wb + wc + bc$. Observe that $P'$ is a Hamiltonian path on $G$, and that $P'$ has two crossing edges, $bc, wc$.

	Now, apply the cut condition to $P'$, and stop at the first backbite in $X$ that deletes either of $wc, bc$. All free ends up to then have color $h$, so all pivots have the opposite color. Since $w$ has color $h$, it cannot be a pivot. Hence, $b$ is the pivot deleting one of $wc, bc$. In particular, this backbite has pivot $b$ and deletes $bc$.

	Observe that all backbites above occurred in $X$, and we stopped at the first backbite which deleted a crossing edge. Hence, by Remark \ref{rem:backbite-in-X}, we apply this sequence of backbites to $P \subseteq X$, excepting the final backbite with pivot $b$. If $w$ becomes the free end at some point, we are done. Otherwise, suppose this final backbite takes the form $+xb-bc$, where $x$ is the free end at that point. We instead replace it with the move $+xb-bw$. In this case, $w$ becomes the new free end.
\end{proof}

\begin{prop}\label{prop:strongcut}
	A box of even height is a strong reducer if it has rooted connectivity at every root and satisfies the cut condition for both colors.
\end{prop}
\begin{proof}
	Suppose $X$ is such a box. Observe that property (a) of strong reducers is exactly rooted connectivity. Additionally, property (b) is a direct consequence of Lemma \ref{lem:expose}. For (c), since $X$ satisfies the cut condition for every vertex and color choice, it has the strong cut property. So, $X$ is a strong reducer.
\end{proof}

\subsection{Gluing}\label{sec:glue}

In this subsection and the next, let $W,S$ be $2$-colored graphs with equal sized color classes. We will assume that the free end of every path is white. Fix a black vertex $y_w$ in $W$. We form a new graph $J$ on the vertex sets of $W$ and $S$ in the following way. For each $x_w$ in the set $N_W(y_w)$ of neighbors of $y_w$ in $W$, pick some corresponding vertex $x_s$ in $S$. Do the same to find $y_s$ in $S$. Construct $J$ by taking all edges on $W$ and $S$, and adding the edges $y_wy_s$ and $x_wx_s$. The corresponding vertices $y_s,x_s$ in $S$ are chosen to have the opposite color to $y_w,x_w$ in $W$, but the $x_s$ need not be distinct. We refer to the graph $J$ as a \textit{join} of $W$ and $S$. Here $W$ and $S$ need not be boxes, and the corresponding vertices are chosen rather than given by position. For the slab, they will be the ones directly across.

\begin{defn}[Contact change]\label{def:contact}
	Let $u,v$ be distinct black vertices of $S$, and let $s$ be a white vertex of $S$. Add to $S$ a new white vertex $p$, adjacent only to $u$ and $v$. We say that $S$ \emph{can change the contact from $u$ to $v$ at $s$} if free-end backbites take some Hamiltonian path of this graph of the form $p,u,\ldots,s$, written starting from the free end $p$ and rooted at $s$, to one of the form $p,v,\ldots,s$.
\end{defn}

We observe that the same sequence of backbites holds after adding edges to $S$. Now, for the rest of this subsection we assume that
\begin{enumerate}
	\item[(i)] $S$ satisfies the cut condition for white at every vertex,
	\item[(ii)] $S$ has rooted connectivity at every black root,
	\item[(iii)] for each $x_w\in N_W(y_w)$, we can change the contact in $S$ from every black $u\ne x_s$ to $x_s$ at $y_s$.
\end{enumerate}

Let $G$ be a graph containing $J$ as an induced subgraph. Let $H$ be a rooted Hamiltonian path of $G$. We call $H$ \emph{crossing reduced} if no sequence of free-end backbites in $J$ reduces the number of crossing edges of $J$. If $G=J$ there are no such edges, so every $H$ is crossing reduced.

\begin{defn}[Insertion]\label{def:insertion}
	Let $G$ be a graph containing $S$ as an induced subgraph. Let $Q$ be a Hamiltonian path of $G\setminus S$, let $ab$ be an edge of $Q$, and let $P$ be a Hamiltonian path of $S$. If replacing $ab$ in $Q$ by $a,P,b$ gives a path $H$ of $G$, we call $H$ an \emph{insertion} of $P$ into $Q$ at $ab$. This generalizes the insertions of \cref{sec:induction}.
\end{defn}

\begin{lem}[Visiting $S$ once]\label{lem:reach}
	Let $G$ contain $J$ as an induced subgraph. Suppose $H$ is a rooted Hamiltonian path of $G$, whose first vertex in $J$ is $\rho$. Assume $\rho\in W$, and $W$ satisfies the cut condition at $\rho$ for white. If $H$ is crossing reduced, with free end in $J$, then free-end backbites in $J$ take $H$ to a path which, written starting from its free end, has the form
		\begin{equation}\label{eq:stretch}
			\ldots, r,\ \underbrace{u,\ldots,y_s}_{S},\ y_w, \ldots
		\end{equation}
	for $u, \ldots, y_s$ a Hamiltonian path of $S$, with either $r\in N_W(y_w)$ and $u=r_s$, or $r\notin J$. Here $r_s$ is the vertex of $S$ corresponding to $r$.
\end{lem}
\begin{proof}
	Consider the set of all paths connected to $H$ by free-end backbites in $J$. Choose one minimizing the number of $S$-$W$ crossing edges. Call this path $H'$. Since all free-end backbites occur in $J$, $H'$ is still crossing reduced, and $\rho$ is still the initial vertex of $H'$ in $J$. The free end of $H'$ is still a white vertex of $J$, since a backbite that moved it out of $J$ would delete a crossing edge of $J$. First, the free end cannot lie in $W$. Indeed, if the free end lies in $W$, and $H'$ has more than one crossing edge of $W$, then applying the cut condition of $W$ at $\rho$ for white, we reduce the number of edges between $G \setminus W$ and $W$. Since $H'$ is already crossing reduced, this removes an $S$-$W$ crossing edge, a contradiction. Therefore, $H'$ has at most one crossing edge of $W$. Then the part of $H'$ from $\rho$ to the free end lies in $W$. In particular, $H'$ cannot cover $S$, a contradiction.

	Hence, the free end lies in $S$. Again, $S$ satisfies the cut condition for white at every vertex, and $H'$ has white free end. Therefore, if $H'$ has more than one crossing edge into $S$, we again apply the cut condition to reduce the number of $S$-$W$ crossing edges, a contradiction. Thus, $H'$ has the form $Q, P$, where $Q$ is Hamiltonian on $G \setminus S$, and $P$ is Hamiltonian on $S$.

	Let $u$ be the first vertex of $P$, and let $r$ be the last vertex of $Q$. Since the free end is white, $u$ is black. By \cref{lem:expose}, applied to $S$ with root $u$, free-end backbites in $S$ take $P$ to a path $u,\ldots,y_s$. Since $u$ and $y_w$ are both black, they are not adjacent, so $y_w\neq r$. Let $x$ be the vertex after $y_w$ on $Q$. Our path is now
		\[ \ldots, y_w, x, \ldots, r,\ \underbrace{u,\ldots,y_s}_{S}. \]
	Let $y_s$ bite onto $y_w$, deleting $y_wx$. Written starting from the new free end $x$, the result is
		\[ x,\ldots,r,\ \underbrace{u,\ldots,y_s}_{S},\ y_w,\ldots \]
	as in \eqref{eq:stretch}. If $r\in J$, then $r\in W$, so $ru$ is an edge between $W$ and $S$. Since $u$ is black, $u\neq y_s$, so $r\in N_W(y_w)$ and $u=r_s$.
\end{proof}

\begin{lem}[Choosing the path through $S$]\label{lem:choose}
	Suppose $H$, written starting from its free end, has the form
		\begin{equation}\label{eq:lift}
			x_w,\ldots,r,\ \underbrace{u,\ldots,y_s}_{S},\ y_w,\ldots
		\end{equation}
	for $u, \ldots, y_s$ a Hamiltonian path on $S$, with $x_w\in N_W(y_w)$, where $r=x_w$ is allowed. Then free-end backbites in $J$ can replace $u,\ldots,y_s$ by any other Hamiltonian path of $S$ from $u$ to $y_s$, leaving the rest of $H$ unchanged.
\end{lem}
\begin{proof}
	Let $x_w$ bite onto $y_w$, deleting $y_sy_w$. This gives
		\[ \underbrace{y_s,\ldots,u}_{S},\ r,\ldots,x_w,\ y_w,\ldots . \]
	By rooted connectivity of $S$ at $u$, free-end backbites take the part in $S$ to the reverse of the path we want. Then let $y_s$ bite onto $y_w$, deleting $x_wy_w$.
\end{proof}

\begin{lem}[Lifting a backbite]\label{lem:liftbite}
	Suppose $H$, written in one of its two directions, has the form
		\[ \ldots,r,\ \underbrace{u,\ldots,y_s}_{S},\ y_w,\ldots \]
	for $u,\ldots,y_s$ a Hamiltonian path of $S$, with either $r\in N_W(y_w)$ or $r\notin J$. Let $G'$ be $G$ with the edge $ry_w$ added if it is missing, so that in $G'$, $H$ is an insertion into a Hamiltonian path $Q_0$ of $G'\setminus S$ at $ry_w$. Give $Q_0$ the same root and free end as $H$. Let $Q_0\to Q_1$ be a free-end backbite in $W$ with a white free end in $W$.
	\begin{enumerate}
		\item[(i)] If $Q_0\to Q_1$ does not delete a crossing edge of $W$, then free-end backbites in $J$ take $H$ to an insertion into $Q_1$ at an edge containing $y_w$, with $y_s$ next to $y_w$.
		\item[(ii)] If $Q_0\to Q_1$ deletes a crossing edge of $W$, then free-end backbites in $J$ take $H$ to a path with fewer crossing edges of $J$.
	\end{enumerate}
\end{lem}
\begin{proof}
	Suppose first that $Q_0\to Q_1$ does not delete $ry_w$. Make the same backbite on $H$. The stretch through $S$ is carried along, possibly reversed, and the same edge is deleted. This proves both parts in this case.

	Suppose now that it deletes $ry_w$. The pivot is a black vertex of $W$. If $r\in W$ then $r$ is white, so in all cases the pivot is $y_w$. Let $x_w$ be the free end. Then $x_w\in N_W(y_w)$ and $x_w\ne r$, and $H$ has the form \eqref{eq:lift}. We want to reach
		\begin{equation}\label{eq:lifted}
			r,\ldots,x_w,\ \underbrace{x_s,\ldots,y_s}_{S},\ y_w,\ldots
		\end{equation}
	by backbites of which the last deletes $ru$. If $r\in W$, then $ry_w$ is not a crossing edge of $W$, and \eqref{eq:lifted} is an insertion into $Q_1$ at the edge $x_wy_w$, as (i) requires. If $r\notin J$, then $ry_w$ is a crossing edge of $W$ and $ru$ is one of $J$, so \eqref{eq:lifted} has fewer, as (ii) requires.

	If $u=x_s$, let $x_w$ bite onto $u$, deleting $ru$. This gives \eqref{eq:lifted}.

	If $u\ne x_s$, take a sequence of paths changing the contact from $u$ to $x_s$ at $y_s$. Let $T_1$ be the first path in it that begins $p,x_s$, and let $T_0$ be the last path before $T_1$ that begins $p,u$. By \cref{lem:choose} we may assume that the stretch $u,\ldots,y_s$ in \eqref{eq:lift} is the one in $T_0$. The first backbite after $T_0$ is $p$ biting onto $x_s$. From then until $T_1$, the vertex $p$ is not the free end, so it lies between $u$ and $x_s$ on the path. It is never a pivot, since it is white. The last backbite has pivot $u$ and deletes $pu$.

	Now make the same backbites on $H$, with the stretch $x_w,\ldots,r$ in place of $p$, where $r$ is joined to $u$ and $x_w$ bites onto $x_s$, and with the part of $H$ from $y_w$ on held fixed. The stretch $x_w,\ldots,r$ is carried along whole, and the last backbite deletes $ru$ and gives \eqref{eq:lifted}.
\end{proof}

\begin{prop}[Gluing preserves the cut condition]\label{prop:gluecut}
	Suppose $W$ satisfies the cut condition at $\rho\in W$ for white. Then $J$ satisfies the cut condition at $\rho$ for white.
\end{prop}
\begin{proof}
	Let $H$ have more than one crossing edge of $J$. Suppose its free end is a white vertex of $J$, and its first vertex in $J$ is $\rho$. Suppose for contradiction that $H$ is crossing reduced. By \cref{lem:reach} we may assume that $H$ contains a stretch \eqref{eq:stretch}. Let $G'$ be $G$ with the edge $ry_w$ added if it is missing. Then in $G'$, $H$ is an insertion into a Hamiltonian path $Q$ of $G'\setminus S$ at $ry_w$.

	The edge $ry_w$ is missing only if $r\notin J$, so $W$ is an induced subgraph of $G'\setminus S$. The path $Q$ has as many crossing edges of $W$ as $H$ has of $J$. These are the same edges, except that $ry_w$ replaces $ru$ when $r\notin J$. So $Q$ has more than one crossing edge of $W$. The path $H$ does not end in $S$, so $Q$ has the same free end as $H$, which is a white vertex of $W$. The first vertex of $Q$ in $W$ is $\rho$. By the cut condition for $W$ at $\rho$, some free-end backbites in $W$ reduce the number of crossing edges of $Q$. Lift them one at a time by \cref{lem:liftbite}, up to the first one that deletes a crossing edge of $W$. This reduces the number of crossing edges of $J$, a contradiction.
\end{proof}

Let $\rho$ be a black vertex of $X$, and let $M$ be a set of black vertices of $X$. For a Hamiltonian path of $X$ rooted at $\rho$, choose one of its edges at each vertex of $M$, which we call the \emph{marked edge} at that vertex. If a free-end backbite $+xy-yz$ deletes the marked edge at $y$, then $xy$ becomes the marked edge at $y$. 

\begin{defn}[Strong rooted connectivity]\label{def:strong}
	We say that $X$ has \emph{strong rooted connectivity at $\rho$ with marked edges at $M$} if there is a Hamiltonian path of $X$ rooted at a black colored vertex $\rho$, and for any two such paths $H$ and $H'$, with any choice of marked edges on each, some sequence of free-end backbites takes $H$ to $H'$ and the marked edges of $H$ to those of $H'$.
\end{defn}

If $M$ is empty, this is rooted connectivity at $\rho$. If $X$ possesses strong rooted connectivity at $\rho$ with marked edges at $M$, then it also has strong rooted connectivity for any subset $N \subseteq M$. 

\begin{prop}[Gluing preserves strong rooted connectivity]\label{prop:glueroot}
	Let $\rho\in W$ be black, and suppose $W$ satisfies the cut condition at $\rho$ for white. Let $M$ be a set of black vertices of $J$ that contains neither $y_w$ nor any $x_s$. Suppose
	\begin{enumerate}
		\item[(i)] $W$ has strong rooted connectivity at $\rho$ with marked edges at $(M\cap W)\cup\{y_w\}$, and
		\item[(ii)] $S$ has strong rooted connectivity at every black root with marked edges at $M\cap S$.
	\end{enumerate}
	Then $J$ has strong rooted connectivity at $\rho$ with marked edges at $M$.
\end{prop}
\begin{proof}
	Take $G=J$, so that $\rho$ is the root. Every insertion in $J$ is made into a Hamiltonian path $Q$ of $W$. One end of the inserted path is white, and $y_s$ is the only white vertex of $S$ with a neighbor in $W$, so the insertion is at an edge $ry_w$ with $r\in N_W(y_w)$. We consider those with $Q$ rooted at $\rho$, and take $ry_w$ as the marked edge of $Q$ at $y_w$. The edges between $S$ and $W$ have black ends only at $y_w$ and at the $x_s$, and none of these lies in $M$. So the marked edges at $M\cap S$ always lie in $S$ and those at $M\cap W$ always lie in $W$, where they are also edges of $Q$. In \cref{lem:choose}, strong rooted connectivity of $S$ at $u=r_s$ lets us choose the marked edges at $M\cap S$ as well as the path through $S$.

	By \cref{lem:reach}, every Hamiltonian path of $J$ rooted at $\rho$, with any choice of marked edges, can be taken to an insertion into a Hamiltonian path of $W$. So it is enough to connect the insertions.

	\emph{Insertions at the same edge.} Let $I_1,I_2$ be two insertions into the same path $Q$ at the same edge $ry_w$, with the same marked edges at $M\cap W$, but with any paths through $S$ and any marked edges at $M\cap S$. Add to $W$ a new vertex $c$ adjacent to $r$ and $y_w$ only, and replace the edge $ry_w$ of $Q$ by $r,c,y_w$. By the cut condition for $W$ at $\rho$, some free-end backbites delete one of the edges $rc$ and $cy_w$. Pivots are black and $r$ is white, so the first backbite to do this has pivot $y_w$ and deletes $cy_w$. Just before it, the path has the form $x_w,\ldots,r,c,y_w,\ldots$ with $x_w\in N_W(y_w)$, where $r=x_w$ is possible. The backbites before it lift to $I_1$ and to $I_2$ with the stretch through $S$ in place of $c$. This takes $I_1$ and $I_2$ to two paths of the form \eqref{eq:lift} that differ only in $S$. \Cref{lem:choose} takes the first of these to the second, and undoing the backbites on the second leads to $I_2$. The backbites in \cref{lem:choose} with pivots outside $S$ have pivot $y_w\notin M$, so the marked edges at $M\cap W$ also agree.

	\emph{Insertions at different edges or into different paths.} By \cref{lem:liftbite}, a backbite $Q_0\to Q_1$ lifts from an insertion into $Q_0$ at its marked edge at $y_w$ to an insertion into $Q_1$ at its marked edge at $y_w$. If the backbite deletes the marked edge $ry_w$, both the marked edge and the insertion move to $x_wy_w$. The other backbites used have pivots in $S\cup\{y_w\}$, so they leave the marked edges at $M\cap W$ alone. The Hamiltonian paths of $W$ rooted at $\rho$, with every choice of marked edges, are connected by hypothesis, so all insertions are connected.

	Finally, there is at least one Hamiltonian path of $J$ rooted at $\rho$. Take one of $W$ with marked edge $ry_w$ at $y_w$, and insert a Hamiltonian path of $S$ from $r_s$ to $y_s$, which exists by rooted connectivity and \cref{lem:expose}.
\end{proof}

\subsection{Chains}\label{sec:tree}

\begin{lem}[Restoring edges]\label{lem:restore}
	Let $X^+$ be obtained from $X$ by adding edges between vertices of opposite colors. Suppose $X$ satisfies the cut condition at $\rho$ for white. Then
	\begin{enumerate}
		\item[(i)] $X^+$ satisfies the cut condition at $\rho$ for white,
		\item[(ii)] if $\rho$ is black and $X$ has rooted connectivity at $\rho$, then so does $X^+$, and
		\item[(iii)] if $\rho$ is black and $X$ has strong rooted connectivity at $\rho$ with marked edges at a set $M$ of black vertices, then so does $X^+$.
	\end{enumerate}
\end{lem}
\begin{proof}
	Let $G$ contain $X^+$ as an induced subgraph, and let $H$ be a rooted Hamiltonian path of $G$ whose free end is a white vertex of $X$ and whose first vertex in $X$ is $\rho$. Suppose that $H$ has more than one crossing edge or uses an added edge. Put a new vertex in the middle of each added edge that $H$ uses, and delete the other added edges from $G$. Now $X$ is an induced subgraph, and $H$ has more than one crossing edge of $X$. By the cut condition for $X$, some free-end backbites in $X$ delete one of these crossing edges. Make the same backbites on the original $H$, up to the first one that does so. All of them add edges of $X$. The last one deletes either a crossing edge of $X^+$ or an added edge. In the second case the free end is still a white vertex of $X$, the first vertex in $X$ is still $\rho$, and $H$ uses fewer added edges. Repeating this, we either reduce the number of crossing edges of $X^+$, as we must if there is more than one, or reach a path with no added edges.

	This proves (i). For (ii), take $G=X^+$. Then there are no crossing edges of $X^+$, so every Hamiltonian path of $X^+$ rooted at $\rho$ can be taken to one of $X$, and these are connected. The same argument with marked edges gives (iii).
\end{proof}

Let $Z_1, \ldots, Z_n$ be disjoint $2$-colored graphs, called \textit{tiles}. We additionally require that each $Z_i$ have equal sized color classes. In each $Z_i$ choose a black vertex $y_i^+$ if $i<n$, and a black vertex $y_i^-$ if $i>1$. We call these the \emph{gluing vertices} of $Z_i$. We build a graph $Z$ from the tiles by adding, for each $i<n$, the edges of a join of $Z_i$ and $Z_{i+1}$ at $y_i^+$, and the edges of a join of $Z_{i+1}$ and $Z_i$ at $y_{i+1}^-$. We say that $Z$ is a \emph{chain} if
	\begin{enumerate}
		\item[(i)] $y_i^+\ne y_i^-$ for $1<i<n$, and
		\item[(ii)] in the join at $y_i^+$, no corresponding vertex in $Z_{i+1}$ is $y_{i+1}^+$, and in the join at $y_{i+1}^-$, no corresponding vertex in $Z_i$ is $y_i^-$.
	\end{enumerate}

\begin{lem}[Gluing a chain]\label{cor:tree}
	Let $Z$ be a chain. Suppose that
	\begin{enumerate}
		\item[(i)] each $Z_i$ satisfies the cut condition for white at every vertex,
		\item[(ii)] each $Z_i$ has strong rooted connectivity at every black root with marked edges at its gluing vertices, and
		\item[(iii)] for each $i<n$, we can make the contact changes in condition (iii) of \cref{sec:glue} in $Z_{i+1}$ for the join at $y_i^+$, and in $Z_i$ for the join at $y_{i+1}^-$.
	\end{enumerate}
	Then $Z$ satisfies the cut condition for white at every vertex, and has rooted connectivity at every black root.
\end{lem}
\begin{proof}
	Let $\rho$ be a vertex of $Z$, and let $Z_m$ be the tile containing it. In $Z$, consecutive tiles are joined in both directions, but we only need the joins that point away from $Z_m$. Let $Z'$ be the graph with the edges inside the tiles and the edges of the joins at $y_i^+$ for $m\le i<n$ and at $y_i^-$ for $1<i\le m$. By \cref{lem:restore} it is enough to prove the claims at $\rho$ for $Z'$. We prove them for larger and larger parts of $Z'$, starting with $Z_m$ and adding one tile at a time at either end.

	For $a\le m\le b$, let $W$ be the part of $Z'$ on $Z_a,\ldots,Z_b$, and let $M=\{y_a^-,y_b^+\}$, leaving out $y_1^-$ and $y_n^+$, which do not exist. We show that $W$ satisfies the cut condition at $\rho$ for white and, if $\rho$ is black, has strong rooted connectivity at $\rho$ with marked edges at $M$. For $a=b=m$ this is (i) and (ii). For $a=1$ and $b=n$ we have $W=Z'$ and $M$ is empty, which gives the claims.

	Suppose this holds for $W$, and that $b<n$. Let $J$ be the part of $Z'$ on $Z_a,\ldots,Z_{b+1}$. We show that the same holds for $J$. The argument for adding $Z_{a-1}$ instead is the same. Let $S=Z_{b+1}$ and $y_w=y_b^+$. We check that $J$ is a join of $W$ and $S$ at $y_w$, which means that all neighbors of $y_w$ in $W$ lie in $Z_b$. Any other edge of $W$ at $y_w$ would belong to the join of $Z_b$ and $Z_{b-1}$. If $b>m$, this is the join at $y_{b-1}^+$, and the black ends of its edges in $Z_b$ are corresponding vertices, which are not $y_b^+$ by (ii) in the definition of a chain. If $b=m$, it is the join at $y_b^-$, and the only black end of its edges in $Z_b$ is $y_b^-$, which is not $y_b^+$ by (i) in that definition.

	By (i)--(iii), $S$ satisfies the conditions of \cref{sec:glue}. Let $M'=\{y_a^-,y_{b+1}^+\}$, again leaving out vertices that do not exist. By (i) and (ii) in the definition of a chain, $M'$ contains neither $y_w$ nor any corresponding vertex $x_s$ in $S$. Also $(M'\cap W)\cup\{y_w\}=M$, and $M'\cap S$ contains only gluing vertices of $S$. So the claims for $J$ follow from \cref{prop:gluecut,prop:glueroot}.
\end{proof}

\subsection{The eleven tiles}\label{sec:tiles}

	The eleven \emph{tiles} are the $2\times b\times c$ boxes listed in \cref{tab:hyp}, where $b$ and $c$ are the digits in the name, each with the two listed edges deleted. Each deleted edge goes from a black vertex on a side of the $b\times c$ rectangle into the box. We call these two black vertices the \emph{chosen vertices} of the tile, and the two sides, including both layers, its \emph{chosen sides}.

\begin{lem}[The tiles]\label{lem:tiles}
	Each of the eleven tiles \tile{D36}, \tile{D37}, \tile{D44}, \tile{D45}, \tile{T36}, \tile{T37}, \tile{T44}, \tile{T45}, \tile{T46}, \tile{T47}, \tile{T55} (listed in \cref{tab:hyp})
	\begin{enumerate}
		\item[(i)] satisfies the cut condition for white at every vertex,
		\item[(ii)] has strong rooted connectivity at every black root with marked edges at its two chosen vertices, and
		\item[(iii)] can change the contact from any black $u$ to any other black $v$ on a chosen side, at any white $s$ on that side that is not at a corner.
	\end{enumerate}
\end{lem}
\begin{proof}
	This is checked by computer. See \cref{sec:checks}.
\end{proof}

\begin{lem}[Slabs have spanning chains]\label{lem:spanning}
	For $m,n\ge6$, the slab $D\times[2]$ has a spanning subgraph $Z$ that is a chain, such that
	\begin{enumerate}
		\item[(i)] each $Z_i$ is one of the eleven tiles, up to reflections and exchanging axes, and each of its gluing vertices is a chosen vertex of the tile, and
		\item[(ii)] in each join, the corresponding vertices $y_s$ and $x_s$ lie on one of the chosen sides of their tile, and $y_s$ is not at a corner.
	\end{enumerate}
\end{lem}
\begin{proof}
	\emph{The packing.} We cut the $m\times n$ rectangle into strips of length $n$, and then cut each strip into boxes that span its width. We use boxes of the following sizes.
	\begin{center}
		\begin{tabular}{c|c}
			strip width & box lengths \\
			\hline
			$4$ & $4$, $5$, $6$ \\
			$6$ & $3$, $4$ \\
			$7$ & $3$, $4$
		\end{tabular}
	\end{center}
	In a strip of width $4$, the lengths add up to every $n\ge8$, and in a strip of width $6$ or $7$, to every $n\ge6$. The widths $4$, $6$ and $7$ add up to every $m\ge6$ except $9$.

	If one side of the rectangle is $6$ or $7$, we use a single strip of that width. If both sides are at least $8$ and they are not both $9$, we divide a side other than $9$ into widths $4$, $6$ and $7$. If both sides are $9$, we divide each of them into $4$ and $5$, which gives four boxes.

	\emph{The chain.} Go up the first strip, down the second, and so on. We call a tile \emph{straight} if its chosen sides are opposite, and a \emph{turn} if they are adjacent. Use turns for the two end boxes of each strip and straight tiles for the others. The straight tiles come only in the shortest length for each width. So in each strip we use at least two boxes, at most two of them longer than the shortest length, and order them so that the longer ones are at the ends. This is always possible. By \cref{tab:hyp} there is a tile of each size needed, up to reflections and exchanging axes. The chosen sides of a turn are the side facing into the strip and the side facing the next or previous strip. At the two ends of the chain there is no such strip, and we choose either side. Reflect the layers of a tile if necessary, so that its colors match those of the slab. In each join, the corresponding vertices are the ones directly across.

	We check that this is a chain. The two chosen vertices of a tile are on different chosen sides and not at a corner, so they are distinct. Within a strip, the sides of consecutive tiles that face each other have the same length. Between strips, two turns face each other, and their sides can have different lengths. In a turn, each chosen vertex is next to the end of its side that the two chosen sides do not share. So here both chosen vertices are next to the outer end of the strips, where the two sides line up, and both sides have length at least $3$.

	Let $y_w$ be a gluing vertex of a tile $C$, and let $S$ be the tile joined there. Then $y_s$ is white and lies on the side of $S$ facing $C$, not at a corner. Since the edge from $y_w$ into the box is deleted, the neighbors of $y_w$ in $C$ are the two next to it along the side and the one in the other layer. So each $x_w\in N_C(y_w)$ has a black vertex $x_s$ directly across from it, on the side of $S$ facing $C$. It is not the other chosen vertex of $S$, which is on the other chosen side and not at a corner.
\end{proof}

\begin{proof}[Proof of \cref{thm:slab}]
	Let $Z$ be the chain in \cref{lem:spanning}. By \cref{lem:tiles}, it satisfies the hypotheses of \cref{cor:tree}, where for the contact changes we take $s=y_s$ and $v=x_s$. So $Z$ satisfies the cut condition for white at every vertex, and has rooted connectivity at every black root. The slab is obtained from $Z$ by adding edges between vertices of opposite colors, so by \cref{lem:restore} it has the same two properties. Reflecting the layers exchanges the colors, so the slab satisfies the cut condition for both colors and has rooted connectivity at every root. Its height $2$ is even, so it is a strong reducer by \cref{prop:strongcut}.
\end{proof}

\subsection{Finite computations}\label{sec:checks}

We now describe how \cref{lem:tiles} is checked. Parts (ii) and (iii) are statements about the Hamiltonian paths of a fixed finite graph, namely the tile, or the tile with the vertex $p$ of \cref{def:contact} added, so they can be checked directly by computer. Part (i) refers to every graph $G$ containing the tile, so we first restate it in terms of the tile alone.

\emph{From graphs to arrangements.} The cut condition for $X$ refers to every graph $G$ containing $X$. To check it by computer we record only the part of a Hamiltonian path that lies in $X$. An \emph{arrangement} of $X$ is an ordering $v_1,\ldots,v_n$ of the vertices of $X$ in which each consecutive pair is joined either by an edge of $X$ or by a \emph{gap}. A gap is allowed even between neighbors. The free end is $v_1$. It can bite onto any neighbor $v_i$ in $X$, unless $i=2$ and $v_1v_2$ is already joined by an edge. This removes the edge or gap between $v_{i-1}$ and $v_i$, joins $v_1$ to $v_i$ by an edge, and gives the arrangement
	\[ v_{i-1},\ldots,v_1,v_i,\ldots,v_n . \]
If a gap was removed, we say that the bite \emph{cuts} the gap.

\begin{lem}\label{lem:arrangements}
	Suppose that from every arrangement of $X$ with at least one gap, with $v_1$ of color $h$ and $v_n=\rho$, some sequence of bites cuts a gap. Then $X$ satisfies the cut condition at $\rho$ for color $h$.
\end{lem}
\begin{proof}
	Let $G$ and $H$ be as in \cref{def:cut}. List the vertices of $X$ in the order in which $H$ visits them, starting at the free end. Join consecutive vertices by an edge if $H$ uses that edge, and by a gap if $H$ leaves $X$ between them. This is an arrangement ending at $\rho$. It has a gap, since $H$ returns to $X$ after leaving it. Take a sequence of bites up to the first one that cuts a gap, and make the corresponding free-end backbites on $H$. Until the last one, the parts of $H$ outside $X$ are carried along whole, possibly reversed. The last one deletes the edge of $H$ that enters its pivot from outside $X$, so $H$ has one fewer crossing edge.
\end{proof}

A tile has finitely many arrangements, so by \cref{lem:arrangements} part (i) of \cref{lem:tiles} also follows from a finite check. Two separately written programs checked all three parts for each of the eleven tiles. The code, including the reductions it uses to save time, and the recorded outputs are in the replication files~\cite{slabreplication}.

\emph{Coordinates.} We use coordinates $(x,y,z)$ starting at zero, and color a vertex white if $x+y+z$ is even. The chosen sides are $y=0$ and $y=b-1$ for the tiles $\tile D$, except for $\tile{D44}$, where they are $z=0$ and $z=c-1$. For the tiles $\tile T$ they are $z=0$ and $y=b-1$. Each chosen side contains exactly one of the corners $(y,z)=(0,0)$ and $(y,z)=(b-1,c-1)$. One step along the side from this corner there is a vertex in each layer, and the black one is the chosen vertex on that side. We delete the edge from it into the box, perpendicular to the side.

\begin{table}[!htb]
\centering
\caption{The eleven tiles. The vertex $(x,y,z)$ is numbered $x+2y+2bz$, and the chosen vertex of each deleted edge is listed first.}
\label{tab:hyp}
\begin{tabular}{ll}
\hline
Tile & Deleted edges\\
\hline
\tile{D36} & 6--8, 29--27\\
\tile{D37} & 6--8, 34--32\\
\tile{D44} & 2--10, 28--20\\
\tile{D45} & 8--10, 31--29\\
\hline
\tile{T36} & 2--8, 29--27\\
\tile{T37} & 2--8, 34--32\\
\tile{T44} & 2--10, 22--20\\
\tile{T45} & 2--10, 31--29\\
\tile{T46} & 2--10, 38--36\\
\tile{T47} & 2--10, 47--45\\
\tile{T55} & 2--12, 38--36\\
\hline
\end{tabular}
\end{table}

\end{document}